\documentclass[11pt,reqno]{amsart}
\usepackage[T1]{fontenc}
\usepackage{amsmath,amssymb,mathtools,microtype}
\usepackage{tikz-cd}
\usepackage[margin=1.04in]{geometry}
\usepackage[hidelinks,unicode]{hyperref}
\hypersetup{pdftitle={Integral Tate conjecture for one-cycles and local-global principle for rationally connected varieties},pdfauthor={Zhiyu Tian and Zheng Xu}}
\numberwithin{equation}{section}
\newtheorem{thm}{Theorem}[section]
\newtheorem{prop}[thm]{Proposition}
\newtheorem{lem}[thm]{Lemma}
\newtheorem{cor}[thm]{Corollary}
\theoremstyle{definition}
\newtheorem{defn}[thm]{Definition}
\newtheorem{conj}[thm]{Conjecture}
\newcommand{\QQ}{\mathbb Q}
\newcommand{\ZZ}{\mathbb Z}
\newcommand{\CC}{\mathbb C}
\newcommand{\AAA}{\mathbb A}
\newcommand{\PP}{\mathbb P}
\newcommand{\FF}{\mathbf F}
\newcommand{\GG}{\mathbf G}
\newcommand{\OO}{\mathcal O}
\newcommand{\cC}{\mathcal C}
\newcommand{\cM}{\mathcal M}
\newcommand{\et}{\mathrm{\acute et}}
\newcommand{\xto}[1]{\xrightarrow{#1}}
\DeclareMathOperator{\CH}{CH}
\DeclareMathOperator{\Pic}{Pic}
\DeclareMathOperator{\Spec}{Spec}
\DeclareMathOperator{\Tr}{Tr}
\DeclareMathOperator{\cl}{cl}
\DeclareMathOperator{\pr}{pr}

\title[Integral Tate conjecture and local-global principle]{Integral Tate conjecture for one-cycles and local-global principle for rationally connected varieties}
\author[Zhiyu Tian and Zheng Xu]{Zhiyu Tian and Zheng Xu}
\date{}

\address{
Beijing International Center for Mathematical Research\\
Peking University\\
100871, Beijing, China}
\email{zhiyutian@bicmr.pku.edu.cn}
\address{Department of Mathematics, Southern University of Science and Technology (SUSTech), 1088 Xueyuan Rd, Nanshan District, Shenzhen, Guangdong, China, 518055}
\email{xuz6@sustech.edu.cn}
\begin{document}
\raggedbottom
\begin{abstract}
We prove the integral Tate
conjecture for $1$-cycles on smooth projective varieties over finite fields that is geometrically a separably rationally connected (SRC) fibrations over a curve,
 and deduce Colliot-Th\'el\`ene's cohomological local–global principle for zero-cycles on smooth projective
geometrically separably rationally connected varieties over global function fields admitting a smooth model. 
The key new ingredients are three results of independent interest. For a smooth projective separably rationally
connected (SRC) variety over an algebraically closed field and for every invertible prime $\ell$,  we prove that integral Tate conjecture for the $\ell$-adic
cycle class map for $1$-cycles, the vanishing of the $\ell$-adic Griffiths group, and that third $\ell$-adic homology is generated by smooth projective surfaces via Gysin push-forward. These three results were previously conjectured by Voisin.  
\end{abstract}
\maketitle

\section{Introduction}\label{sec:intro}
\subsection{Main results\label{subsec:results}}

We study one-cycles on rationally connected varieties over algebraically
closed fields and finite fields, and zero-cycles over global function
fields. 

\subsection*{Integral Tate conjecture for one-cycles over finite fields and local-global principle over global function fields}
 The integral Tate conjecture for one-cycles over $\FF_q$ is the following.
\begin{conj}\label{conj:ITC}
    Let $X_0/\FF_q$ be a smooth projective variety of dimension $d\ge1$. For every prime $\ell\nmid q$, the cycle class
map induces a surjection
\begin{equation*}
 \CH_1(X_0)\otimes\ZZ_\ell\twoheadrightarrow
 H^{2d-2}_{\et}(X_0,\ZZ_\ell(d-1)).
\end{equation*}
\end{conj}

Perhaps one of the main interest in this conjecture is because of its connection to a conjecture of Colliot-Th\'el\`ene on cohomological local-global principle for zero-cycles, which we will now discuss.

Let $C_0/\FF_q$ be a smooth projective geometrically connected curve
with function field $K$. 
Denote by $\Omega_K$ the set of places of $K$. Fix a prime
$\ell\nmid q$. For a smooth projective $r$-fold $V/K$, let
$V_w=V\times_K K_w$, where $K_w$ is the completion at $w \in \Omega_K$. 
For
$m=\ell^v$ the local cycle class map is
\[
 \cl_{w,m}:\CH_0(V_w)\longrightarrow H^{2r}_{\et}(V_w,\mu_m^{\otimes r}).
\]
A family $z=(z_w)_w\in\prod_{w\in|C_0|}\CH_0(V_w)$ is orthogonal to
$\operatorname{Br}(V)[\ell^\infty]$ if
\[
 \sum_{w\in|C_0|}\operatorname{inv}_w\langle a,z_w\rangle=0
       \qquad(a\in\operatorname{Br}(V)[\ell^\infty]).
\]
Here $\langle a,[P]\rangle=\operatorname{Cor}_{\kappa(P)/K_w}a(P)$
for $P$ a closed point of $V_w$, and $\operatorname{inv}_w$ is the
local invariant. For each $a$ the sum has finite support by properness.

Colliot-Th\'el\`ene's cohomological local--global conjecture asks whether
orthogonality to the Brauer group suffices to approximate local zero-cycle
classes in cohomology \cite[Conjecture~2.2]{CT99}. 
\begin{conj}[Colliot-Th\'el\`ene, {\cite[Conjecture~2.2]{CT99}}]\label{conj:CT}
Keep the same notations as above.
    For each family of zero-cycles $(z_w)_w \in \CH_0(V_w), w \in \Omega_K,$ orthogonal
to $\operatorname{Br}(V)[\ell^\infty]$, and each $m=\ell^v$, $v\ge1$,
there is a zero-cycle $z_m\in\CH_0(V)$ satisfying
\begin{equation}\label{eq:local-global-conjecture}
 \cl_{w,m}\bigl((z_m)_{K_w}\bigr)=\cl_{w,m}(z_w)
                  \qquad(w\in \Omega_K).
\end{equation}
In particular, if every $z_w$ has degree prime to $\ell$, then $V$ has a zero-cycle
of degree prime to $\ell$.
\end{conj}
When the variety $V$ admits a projective
model over $C_0$ with smooth total space over $\FF_q$, the integral Tate conjecture (Conjecture \ref{conj:ITC}) for the total space implies
this approximation \cite[Corollary~(8-6)]{Sai89}, \cite[Proposition~3.2]{CT99}.

Colliot-Th\'el\`ene and Kahn studied the surjectivity of the $\ZZ_\ell$-coefficient cycle class map of codimension $2$ cycles and its relation with the degree $3$ unramified cohomology $H^3_{\text{nr}}(X, \QQ_\ell/\ZZ_\ell(2))$ in \cite{CTK13} (over the complex numbers, such a relation is studied in \cite{CTV12}). For threefolds, this is closely related to the integral Tate conjecture for one-cycles.
Over finite fields, several groups of authors proved the vanishing of the degree $3$ unramified cohomology on certain threefolds and deduced the integral Tate conjecture for one-cycles, and thus proving Conjecture \ref{conj:ITC} and \ref{conj:CT} for some surfaces defined over a global function field. See, for example, \cite{PS16} for the case of conic bundles over a surface for which the Tate conjecture is known, \cite{CTS23} and \cite{Sca22} for the case of a product of a curve with a $\text{CH}_0$-trivial surface.

There is a vast literature on the local-global principles for zero-cycles/rational points on geometrically rational surfaces. Let us only mention a few relevant results and refer the readers to survey articles such as \cite{Wit18} etc. for a more comprehensive list.
Work of Colliot-Th\'el\`ene \cite{CT00} made important progress towards the analgous version Conjecture \ref{conj:CT} for ruled surfaces defined over number fields. Together with later works of Frossard \cite{Fro03}, van Hamel \cite{vH03}, they proved that the analogous local-global principle Conjecture over number fields holds  if the Jacobian of the base curve has finite Tate-Shafarevich group.

Colliot-Th\'el\`ene-Swinnerton-Dyer \cite{CTSD12} studied the integral Tate conjecture and the local-global principle for zero-cycles on surfaces of the form $(f+tg=0)\subset \PP^3 \times \AAA^1_t$.
Building on work of Koll\'ar-Tian \cite{KT25}, Scavia-Suzuki
\cite{SS25}, and Suslin-Voevodsky \cite{SV96}, and ideas of Voisin \cite{Voi22}, Benoist-Ottem \cite{BO21}, the first named author proved integral Tate conjecture for a
smooth projective threefold fibred over a curve with smooth geometrically
rational generic surface, and gave a criterion for surjectivity for separably rationally connected fibrations in any
dimension \cite[Theorems~1.7 and~1.11]{Tia25}. As a corollary, the local-global principle modulo Brauer-Manin obstruction for geometrically rational surfaces over
global function fields is true \cite[Theorem~1.4]{Tia25}.

In this paper, we apply the criteria of the first named author, and prove the following
theorems. Here geometric separably rationally connected fibration means that
$X=X_0\times_{\FF_q}\overline{\FF}_q$ is integral and admits a morphism to a smooth projective curve with separably rationally connected general fibers.
Cohomology over $\FF_q$ is continuous \'etale cohomology.

\begin{thm}\label{thm:tate}
Let $X_0/\FF_q$ be a smooth projective variety of dimension $d\ge1$ and geometrically an separably rationally connected fibration over a curve. For every prime $\ell\nmid q$, the cycle class
map induces a surjection
\begin{equation}\label{eq:tate}
 \CH_1(X_0)\otimes\ZZ_\ell\twoheadrightarrow
 H^{2d-2}_{\et}(X_0,\ZZ_\ell(d-1)).
\end{equation}
\end{thm}

\begin{thm}\label{thm:local-global}
Let $V/K$ be smooth projective and geometrically integral of dimension
$r\ge1$, with $V_{\overline K}$ separably rationally connected.
Suppose $V$ has a flat projective model $X_0\to C_0$ with $X_0$
smooth projective over $\FF_q$. For each family of zero-cycles $(z_w)_w \in \CH_0(V_w), w \in \Omega_K,$ orthogonal
to $\operatorname{Br}(V)[\ell^\infty]$, and each $m=\ell^v$, $v\ge1$,
there is a zero-cycle $z_m\in\CH_0(V)$ satisfying
\begin{equation}\label{eq:local-global-all}
 \cl_{w,m}\bigl((z_m)_{K_w}\bigr)=\cl_{w,m}(z_w)
                  \qquad(w\in \Omega_K).
\end{equation}
In particular, if every $z_w$ has degree prime to $\ell$, then $V$ has a zero-cycle
of degree prime to $\ell$.
\end{thm}

We now explain some of the new results leading to the proof of Theorem \ref{thm:tate} and thus Theorem \ref{thm:local-global}.

Voisin made the following conjectures on a separably rationally connected $d$-fold. 

Write $B_1(X)$ for the group of one-cycles modulo algebraic equivalence. Over $\CC$
the Griffiths group of one-cycles is the kernel of the cycle class map from $B_1(X)$ to the integral Betti cohomology. Over an
algebraically closed field of characteristic $p>0$ we consider the analogous
$\ell$-primary Griffiths group in $B_1(X)\otimes \ZZ_\ell$ for $\ell\ne p$
(Definition~\ref{def:griff}).

\begin{conj}[Voisin]\label{conj:IHC_RC}
 Let $X$ be a smooth projective separably rationally connected variety of dimension $d$ defined over an algebraically closed field $k$. For every prime $\ell\ne\operatorname{char}k$, 
 \begin{enumerate}
     \item  \textbf{The integral Hodge/Tate conjecture:}
     the group $H^{2d-2}_{\et}(X,\ZZ_\ell(d-1))$ is algebraic. If $X$ is defined over the complex numbers, then $H^{2d-2}_{\text{sing}}(X,\ZZ)$ is algebraic.
     \item \textbf{Vanishing of Griffiths group:} the $\ell$-primary Griffiths group for one-cycles vanishes. If $X$ is defined over the complex numbers, the Griffiths group of one-cycles vanishes.
    \item \textbf{Coniveau filtration on $H^{2d-3}$:} 
    the cohomology $H^{2d-3}(X, \ZZ_\ell)$ is supported on surfaces. If $X$ is defined over the complex numbers, the same is true for integral singular cohomology $H^{2d-3}$.

 \end{enumerate}
\end{conj}
Here algebraicity means that the cycle class map from $\CH_1(X)\otimes\ZZ_\ell$
in \'etale cohomology, or from $\CH_1(X)$ in integral Betti cohomology,
is surjective. In characteristic zero rational connectedness
is equivalent to separable rational connectedness
\cite[Definition--Theorem~1.1]{Kol99}.

We prove these three conjectures. Here are some more detailed discussions.

\subsection*{Integral Hodge/Tate conjecture} 
Schoen proved that,
assuming the Tate conjecture for divisors on surfaces over finite fields, one-cycles over $\overline{\FF}_q$ generate the integral classes
fixed by an open subgroup of Galois \cite{Sch98}. 
Over $\CC$, Voisin proved the integral Hodge conjecture in degree four
for smooth projective uniruled threefolds \cite[Theorem~2]{Voi06}.
H\"oring and Voisin proved the conjecture for one-cycles on smooth Fano
fourfolds and on smooth Fano fivefolds of index two \cite[Theorem~1.7]{HV11}.
In arbitrary dimension, using the above mentioned result of Schoen, Voisin deduced the assertion for rationally
connected varieties from the Tate conjecture for divisors on surfaces
over finite fields \cite[Theorem~1.6]{Voi13}.

Fix a very ample line bundle $H$ on $X$. For a map $u:\PP^1_k\to X$ put
$\deg_H u=\deg u^*H$. If $u$ is nonconstant, this is the product of
the generic degree of $u$ over its image and the $H$-degree of that image.
For a prime $\ell$ invertible in $k$, write
\begin{equation}\label{eq:kernel}
 B_{\ell,d}(X,H)=\bigcap_{\deg_H u\le d}
 \ker\!\left[H^2_{\et}(X,\mu_\ell)\xto{u^*}
                     H^2_{\et}(\PP^1_k,\mu_\ell)\right].
\end{equation}

\begin{thm}\label{thm:main}
Let $X$ be a smooth projective separably rationally connected variety of dimension $n\ge1$ over
an algebraically closed field $k$, with a very ample line bundle $H$.
There is an integer $d_*=d_*(X,H)>0$ such that for every prime
$\ell$ invertible in $k$,
\[
 B_{\ell,d_*}(X,H)=0 .
\]
The classes $u_*[\PP^1_k]$ with $\deg_Hu\le d_*$ generate
$H^{2n-2}_{\et}(X,\ZZ_\ell(n-1))$ over $\ZZ_\ell$.
\end{thm}

Over $\CC$, Koll\'ar asked whether rational curves generate
$H_2(X(\CC),\ZZ)$ \cite[Question~3(1)]{Kol10}. Tian and Zong proved
that rational curves generate $\CH_1(X)$ \cite[Theorem~1.3]{TZ14}.
Theorem~\ref{thm:main} bounds the degrees needed in homology
independently of $\ell$.

\subsection*{Vanishing of Griffiths group of one-cycles}

\begin{thm}\label{thm:griff}
Let $X$ be a smooth projective separably rationally connected variety of dimension $n\ge1$ over
an algebraically closed field $k$. For each prime $\ell$ invertible
in $k$, for $m=\ell^v$, $v\ge1$,
evaluation on curves induces a surjection
\begin{equation}\label{eq:characters}
 H^2_{\et}(X,\mu_m)\twoheadrightarrow
 \operatorname{Hom}_{\ZZ/m}\bigl(B_1(X)/m,\ZZ/m\bigr). 
\end{equation}
In particular, the $\ell$-primary Griffiths group vanishies $\operatorname{Griff}_{1,\ell}(X)=0$. 
\end{thm}

\begin{cor}\label{cor:complex}
Let $X$ be a smooth projective rationally connected complex variety.
The cycle class map is an isomorphism
\[
                 B_1(X)\xrightarrow{\ \sim\ }H_2(X(\CC),\ZZ).
\]
For every very ample $H$ there is an integer $d_*(X,H)>0$ such that the
classes $u_*[\PP^1(\CC)]$ with $\deg_Hu\le d_*(X,H)$ generate
$H_2(X(\CC),\ZZ)$, including its torsion.
\end{cor}

Bloch and Srinivas proved that the Griffiths group in
codimension two vanishes on a smooth projective complex variety whose
zero-cycles are supported on a surface \cite{BS83}. This applies to
one-cycles on a rationally connected threefold, since its Chow group of
zero-cycles is supported on a point. 

\subsection*{Coniveau and strong coniveau on the third homology}
Write $H_i(Y,\Lambda)$ for Borel--Moore \'etale homology with coefficients $\Lambda$.
For $Y$ smooth of pure dimension $d$, purity gives
\begin{equation}\label{eq:BM-purity}
 H_i(Y,\Lambda)\simeq H^{2d-i}_{\et}(Y,\Lambda(d)).
\end{equation}

Benoist-Ottem \cite{BO21} raised the comparison question of strong coniveau and coniveau filtration for integral cohomology.
Voisin \cite{Voi22} was the first to study the two filtrations on $H^{2d-3}(X, \ZZ)\cong H_3(X, \ZZ)$ for rationally connected varieties and threefolds over the complex numbers. 
 For varieties separably
rationally connected in codimension one, the first named author identified ordinary and
strong coniveau in degree $2d-3$ \cite[Theorem~5.16]{Tia25}.

\begin{thm}\label{thm:surface}
Let $X$ be a smooth connected projective separably rationally connected
variety over an algebraically closed field $k$. Fix a prime $\ell$
invertible in $k$. For $\Lambda=\ZZ/\ell^v$ $(v\ge1)$, $\ZZ_\ell$ or
$\QQ_\ell/\ZZ_\ell$, the inclusions $j:S\hookrightarrow X$ of the
closed reduced subschemes of dimension at most two satisfy
\begin{equation}\label{eq:support-main}
 H_3(X,\Lambda)=\sum_{\dim S\le2}j_*H_3(S,\Lambda).
\end{equation}
For $\Lambda=\ZZ_\ell$ the images of proper morphisms $f:T\to X$ from
smooth projective surfaces already generate $H_3(X,\ZZ_\ell)$.
\end{thm}

More precisely, for each $v\ge1$ there is a closed reduced
$S_v\subset X$ of dimension at most two for which restriction gives an injection
\begin{equation}\label{eq:absolute-restriction}
   H^3_{\et}(X,\mu_{\ell^v})\lhook\joinrel\longrightarrow H^3_{\et}(S_v,\mu_{\ell^v}).
\end{equation}
This follows from finite duality and Proposition~\ref{prop:finite-outcomes}.
For $d=\dim X\ge2$, apply \eqref{eq:BM-purity} to the integral assertion
and tensor the resulting cohomology groups with $\ZZ_\ell(-1)$. This gives the equality of Gysin images
\[
 H^{2d-3}_{\et}(X,\ZZ_\ell(d-1))
   =\sum_{f:T\to X} f_*H^1_{\et}(T,\ZZ_\ell(1)).
\]

\subsection{Outline of the proof}\leavevmode\par\nobreak
We first explain the idea in the proof of Theorems \ref{thm:main},\ref{thm:griff}, \ref{thm:surface}.
The common idea is to turn the problem into a new problem about proving the vanishing of some cohomology classes. For example, in the case of integral Hodge conjecture, we just need to show that any cohomology class $\alpha \in H^2(X, \mu_\ell)$ that is trivial on curves is zero. In the following, we omit the coefficient for simplicity.

To prove the vanishing, we use a specific \v Cech cover.
Fix $x\in X(k)$. In Section~\ref{sec:one} we construct a family of very
free maps $f:\PP^1\times W\to X$ of one $H$-degree $e$ such that
$f(0,-)=x$ and $q=f(\infty,-):W\to X$ is a smooth surjection with
geometrically integral generic fibre. Set $Q=W\times_XW$. 
General facts about \v Cech cohomology gives an injection
\[
\text{Ker}(q^*: H^2(X) \to H^2(W)) \to \frac{H^1(Q)}{p_1^*H^1(W)-p_2^*H^1(W)}.
\]

In our situation, we have a lifting from the kernel to $H^1(Q)$ constructed in the following way.
For
$(w_1,w_2)\in Q$, the maps $f_{w_1},f_{w_2}$ agree at $0$ and at
$\infty$. Gluing the two copies of $\PP^1$ at these points gives a
map from a two-gon $D$. Let $\Phi:D\times Q\to X$ be the resulting
family and let $\gamma$ generate $H^1(D,\FF_\ell)$. For
$\alpha$ that vanishes on all curves, the pull-back $\Phi^*\alpha$ has no component of type $(2, 0)$ in the Kunneth decomposition. Write
$(\Phi^*\alpha)^{1,1}=\gamma\boxtimes t_2(\alpha)$ as the component of type $(1,1)$ under the Kunneth decomposition. 
The class $t_2(\alpha)$ is the lift and we prove that $t_2(\alpha)=0$.

For the vanishing, we note that the class $\gamma$ corresponds to an \'etale cover of $D$. There is an explicitly constructed family of elliptic curves $E \to T$ and degree $l$ covers $E' \to E$ over $T$ in
Section~\ref{sec:cusps}. There are two $k$-rational points $a, b \in T(k)$. Over $a$, the cover corresponds to the class $\gamma$. Over $b$, curve $E_b$ is the union of two rational curves and the cover curve is the same union with a degree $\ell$ cyclic cover on each irreducible component.
Such abstract covers can be lifted to stable maps to $X$. By tracing the deformation of the class $\gamma$ along the family over $T$, one can show that the type $(1, 1)$ part is trivial.

The proof of the other two theorems follows the same strategy, but each has its own difficulties to overcome.

\subsection*{AI usage}
The proof of Theorem \ref{thm:main} was found by AI in November 19, 2026, after the authors sent AI a proof of the integral Hodge conjecture using complex analytic method and explicitly asked AI to produce an algebraic proof of the integral Hodge conjecture in October 30, 2026.
After inspecting the AI generated proof, the authors simplified the proof and improved (from the authors' perspective) the structure of the proof by introducing the family of very free curves in Proposition \ref{prop:onefamily}, the use of twisted stable maps, and the current family of stable genus one curves with an isogeny in Lemma \ref{lem:modular}. 

The authors also realized that one can prove Theorem \ref{thm:surface}
and taught AI the key steps in the proof of Theorem \ref{thm:surface} and AI generated a draft.

Partly motivated by the parallel development over the complex numbers (\cite{GTX}), where the vanishing of the Griffiths group is recently obtained, partly motivated by the observation that the vanishing of Griffiths group and coniveau question on $H_3$ are related to paths and loops in the space of one-cycles, the authors were convinced that similar techniques should give Theorem \ref{thm:griff}. 
Later, the authors asked AI to prove the surjectivity of Equation \ref{eq:characters} and AI generated a proof, which, according to the AI generated draft, is motivated by the taught proof of Theorem \ref{thm:surface}.

The idea of using Weil restriction in Section \ref{sec:local-global} is due to the authors.

\subsection*{Acknowledgement}
The first author would like to thank the AI for Math team at PKU, in particular, Liang Xiao and Shuai Chen, for providing the necessary AI tools.

The first author is partially supported by the National Key Project for Research and Development Grant No. 2025YFA1017300 and NSFC Grant No. 12525102.
The second author is supported by start-up and matching funds (Y01286160) from the Southern University of Science and Technology (SUSTech).

\section{Preliminaries}\label{sec:preliminaries}
In Sections~\ref{sec:preliminaries}--\ref{sec:geometric} the ground
field $k$ is algebraically closed. Unless otherwise specified, $\ell$ is a
prime invertible in $k$, $m=\ell^v$ with $v\ge1$, and $\Lambda=\ZZ/m$.
Cohomology with finite coefficients is \'etale, and $\Lambda(1)=\mu_m$.

\subsection{Pointed maps}\label{sec:pointed}
Let $X$ be smooth and projective over $k$ and let $x\in X(k)$.
For a very ample line bundle $H$ on $X$ and a map $u:\PP^1\to X$,
write $\deg_Hu=\deg(u^*H)$.

\begin{defn}\label{def:pointed-map}
\noindent (1) A \emph{pointed map} $(\PP^1,0)\to(X,x)$ is a morphism
$u:\PP^1\to X$ with $u(0)=x$.

\noindent (2) A morphism $u:\PP^1\to X$ is \emph{very free} if
$u^*T_X$ is ample. A pointed map with this property is a \emph{pointed
very free map}. A smooth connected projective variety is
\emph{separably rationally connected} if it admits a very free map.

\noindent (3) A \emph{family of pointed maps} over $V$ is a morphism
$f:\PP^1\times V\to X$ with $f(0,-)=x$. Its \emph{endpoint
evaluation} is $f(\infty,-):V\to X$.
\end{defn}

For $u^*T_X=\bigoplus_i\OO(a_i)$ and distinct $p,z\in\PP^1(k)$,
\begin{equation}\label{eq:free-marks}
 \min_i a_i\ge1\quad\Longleftrightarrow\quad
 H^1(\PP^1,u^*T_X(-p-z))=0 .
\end{equation}
For fibrations over curves we also use the following condition
\cite[Definition~4]{KT25}.
\begin{defn}\label{def:src-one}
A smooth projective variety $Y$ over an algebraically closed field is
\emph{separably rationally connected in codimension one} if it admits
a morphism $u:\PP^1\to Y$ such that $u^*T_Y=\bigoplus_i\OO(a_i)$,
all $a_i\ge0$, and at most one $a_i$ is zero.
\end{defn}

For a morphism $q:Y\to B$ write $Y^{[j]}=Y^{\times_B j}$ for its
$j$-fold fibre product, $j\ge1$.

\begin{lem}\label{lem:powers}
If $q:Y\to B$ is smooth and surjective, $B$ is smooth integral and
the generic fibre of $q$ is geometrically integral, then every
$Y^{[j]}$ is smooth and integral.
\end{lem}
\begin{proof}
Each $Y^{[j]}$ is smooth over $B$, hence regular. Its irreducible
components are open and dominate $B$ by smoothness. Over a geometric
generic point $\bar\eta$ of $B$, the fibre is $(Y_{\bar\eta})^j$,
which is integral. Thus $Y^{[j]}$ is integral.
\end{proof}

\subsection{Nodal curves and their cohomology}
\begin{defn}\label{def:polygon}
For $r\ge1$, the \emph{$r$-gon} is the curve
\[
  D_r=\left(\coprod_{i\in\ZZ/r}\PP^1_i\right)
            \big/\bigl(\infty_i\sim 0_{i+1}\bigr).
\]
\end{defn}
Let $J=J_1\cup J_2$ be a nodal curve whose two subcurves have no
common component. Set $I=J_1\cap J_2$ and let $i_j:J_j\hookrightarrow J$
be the immersions. The ideal of $J_2$ in $J$ is $(i_1)_*\OO_{J_1}(-I)$.
For a vector bundle $\mathcal E$ on $J$ the ideal sequence gives
\begin{equation}\label{eq:pieces}
 0\longrightarrow(i_1)_*(\mathcal E|_{J_1}(-I))
 \longrightarrow\mathcal E\longrightarrow(i_2)_*(\mathcal E|_{J_2})
 \longrightarrow0 .
\end{equation}

\begin{prop}\label{prop:graph}
Let $J$ be a connected proper reduced curve with normalized components
$\widetilde J_i$. Restriction induces
$H^2(J,\Lambda)\simeq\bigoplus_i H^2(\widetilde J_i,\Lambda)$. If $J$ is nodal
with rational normalized components and dual graph $\Gamma$, then
$H^1(J,\Lambda)\simeq H^1(\Gamma,\Lambda)$.
\end{prop}
\begin{proof}
For the assertion in degree two, see
\cite[Expos\'e~XVIII, (1.1.3.2)]{AGV73}. In the nodal case let
$\nu:\widetilde J\to J$ be the normalization and $i_e:\{e\}\hookrightarrow J$
the inclusion of a node. Ordering its two branches gives the normalization sequence
\begin{equation}\label{eq:nodal-normalization}
 0\longrightarrow \Lambda_J\longrightarrow\nu_*\Lambda_{\widetilde J}
 \longrightarrow\bigoplus_e(i_e)_*\Lambda\longrightarrow0,
\end{equation}
where the last map takes the difference of the branch values
\cite[Expos\'e~IX, Th\'eor\`eme~5.1]{Gro71}. Since $\nu$ and $i_e$
are finite, their higher direct images vanish. For rational normalized
components the cohomology sequence is
\[
 0\longrightarrow \Lambda\longrightarrow \Lambda^{V(\Gamma)}
   \xrightarrow{\partial} \Lambda^{E(\Gamma)}
   \longrightarrow H^1(J,\Lambda)\longrightarrow0 ,
\]
where $\partial$ is the incidence map of the dual graph. Thus
$H^1(J,\Lambda)=\operatorname{coker}\partial=H^1(\Gamma,\Lambda)$.
\end{proof}
In particular, $H^1(D_r,\Lambda)=\Lambda$ and $H^1(J,\Lambda)=0$ for a rational tree.
On a two-gon, ordering the branches by their component at both nodes gives
$\partial(a,b)=(a-b,a-b)$ and $H^1(D_2,\Lambda)=\Lambda^2/\bigl(\Lambda\cdot(1,1)\bigr)$.

For a smooth connected projective curve $L$ over an algebraically
closed extension of $k$, let $\Tr_L:H^2(L,\mu_m)\xrightarrow{\sim}\Lambda$
be the trace, normalized by $\Tr_L(c_1(\OO_L(z)))=1$ at any closed
point $z$. Thus $\Tr_L(c_1(M))=\deg(M)\bmod m$ for a line bundle $M$.

\begin{prop}\label{prop:constancy}
Let $\pi:J\to B$ be a projective flat family of nodal curves over a
finite-type $k$-scheme $B$, and let $g:J\to X$ be a morphism to a
$k$-variety. Fix $\alpha\in H^2(X,\mu_m)$.
For a geometric point $b$ of $B$, write $\nu_{b,i}:J_{b,i}\to J_b$
for the normalized components. The total trace
\[
 \tau_{g,\alpha}(b)=
 \sum_i\Tr_{J_{b,i}}\bigl((g_b\circ\nu_{b,i})^*\alpha\bigr)
\]
is locally constant on $B$. For $h:B'\to B$ and
$g'=g\circ\pr_J:J\times_B B'\to X$, one has
$\tau_{g',\alpha}=h^*\tau_{g,\alpha}$ in $H^0(B',\Lambda)$.
\end{prop}
\begin{proof}
Apply the relative trace $R^2\pi_*\mu_m\to \Lambda_B$ to the image of
$g^*\alpha$ in $H^0(B,R^2\pi_*\mu_m)$. The geometric fibres are reduced, so at $b$ this section
is the sum of the component traces. The relative trace pulls back to the trace
for $J\times_B B'\to B'$
\cite[Expos\'e~XVIII, (1.1.3.3) and Proposition~1.1.6]{AGV73}.
\end{proof}

\subsection{Cycle classes and surface support}\label{sec:homology}
For a proper $k$-scheme $Y$, let $\CH_1(Y)_{\rm alg}\subset\CH_1(Y)$
be the subgroup of classes algebraically equivalent to zero. Write
$B_1(Y)=\CH_1(Y)/\CH_1(Y)_{\rm alg}$. For an abelian group $A$,
denote its $\ell$-primary torsion subgroup by $A[\ell^\infty]$.

\begin{defn}\label{def:griff}
Let $X$ be a smooth projective variety of dimension $n$.

\noindent (1) For a prime $\ell$ invertible in $k$, set
\begin{equation}\label{eq:griff-definition}
 \operatorname{Griff}_{1,\ell}(X)=
 \ker\!\left[B_1(X)[\ell^\infty]\xrightarrow{\cl_{\ZZ_\ell}}
               H^{2n-2}_{\et}(X,\ZZ_\ell(n-1))\right].
\end{equation}
\noindent (2) For $k=\CC$, the Griffiths group of one-cycles is
\[
 \operatorname{Griff}_1(X)=
 \ker\!\left[B_1(X)\xrightarrow{\cl_{\ZZ}} H_2(X(\CC),\ZZ)\right].
\]
\end{defn}
For the question whether $\operatorname{Griff}_1(X)$ vanishes for a
smooth projective rationally connected variety over $\CC$, see \cite{Voi19}.

For a separated finite-type $k$-scheme $a_Y:Y\to\Spec k$, set
$H_i(Y,\Lambda)=H^{-i}(Y,Ra_Y^!\Lambda)$. For proper $Y$, duality gives
\[
 H_i(Y,\Lambda)\simeq
 \operatorname{Hom}_\Lambda\bigl(H^i(Y,\Lambda),\Lambda\bigr).
\]
Twisting both arguments of $\operatorname{Hom}_\Lambda$ by $-t$ identifies
this dual with $\operatorname{Hom}_\Lambda(H^i(Y,\Lambda(-t)),\Lambda(-t))$.
For $Y$ smooth of pure dimension $d$, purity
\cite[Expos\'e~XVIII, Th\'eor\`eme~3.2.5]{AGV73} gives
\begin{equation}\label{eq:twisted-purity}
 H_i(Y,\Lambda)\simeq H^{2d-i}_{\et}(Y,\Lambda(d)).
\end{equation}
For any $t\in\ZZ$, the $t$-th Tate twist of the cohomology group on the
right is $H^{2d-i}_{\et}(Y,\Lambda(d+t))$. For $\ZZ_\ell$ and $\QQ_\ell/\ZZ_\ell$
we take inverse and direct limits, respectively.

Over an algebraically closed ground field, fix for each $\ell$ compatible
primitive roots $\zeta_{\ell^v}$ and write $\epsilon_m:\Lambda\xrightarrow{\sim}\mu_m$
for $1\mapsto\zeta_m$. Over $\CC$ take $\zeta_m=\exp(2\pi i/m)$.
We use these identifications for geometric cycle
classes in homology. Over finite fields we use the cycle class maps to
cohomology with their indicated Tate twists.

\begin{defn}\label{def:coniveau}
Let $Y$ be proper over $k$.

\noindent (1) For $\Lambda=\ZZ/\ell^v,\ZZ_\ell$ or $\QQ_\ell/\ZZ_\ell$, set
\[
 N_2H_3(Y,\Lambda)=
 \sum_{\substack{j:S\hookrightarrow Y\\S\ {\rm closed,\ reduced},\ \dim S\le2}}
 j_*H_3(S,\Lambda).
\]
\noindent (2) Write $\widetilde N_2H_3(Y,\ZZ_\ell)$ for the sum
of the images of $f_*:H_3(T,\ZZ_\ell)\to H_3(Y,\ZZ_\ell)$ over
all proper morphisms $f:T\to Y$ from smooth projective surfaces.
\end{defn}
For $Y$ smooth projective of dimension $d\ge2$, localization identifies
the image of $H_3(S,\Lambda)$ with the kernel of restriction on
$H^{2d-3}(Y,\Lambda(d))$ to $Y\setminus S$. Twisting the restriction
map by $t$ gives the corresponding description in $H^{2d-3}(Y,\Lambda(d+t))$.
Thus $N_2$ is ordinary coniveau $N^{d-2}$ in this degree
\cite[Definition~2.23]{Tia25}. For a smooth surface $T$, purity gives
$H_3(T,\ZZ_\ell)\simeq H^1(T,\ZZ_\ell(2))$.
The chosen roots identify this last group with $H^1(T,\ZZ_\ell(1))$.

For a projective $Y$ and an integral curve $D\subset Y$, let
$g:\widetilde D\to Y$ be the normalization followed by inclusion.
Via $\epsilon_m:H^2(Y,\Lambda)\xrightarrow{\sim}H^2(Y,\mu_m)$,
the finite cycle class of $D$ in $H_2(Y,\Lambda)$ is the functional
\begin{equation}\label{eq:cycle-functional}
             \cl_m[D](a)=\Tr_{\widetilde D}(g^*a),
           \qquad a\in H^2(Y,\mu_m).
\end{equation}
This is the proper pushforward of the fundamental class of $\widetilde D$.
Since $\CH_1(Y)_{\rm alg}$ is divisible over $k$
\cite[Lemma~3.2]{TZ14}, the quotient map induces $\CH_1(Y)/m=B_1(Y)/m$.

\begin{lem}\label{lem:surface-characters}
For a reduced projective scheme $S$ of dimension at most two,
$\cl_m:B_1(S)/m\to H_2(S,\Lambda)$ is injective. Every $\Lambda$-linear character
of $B_1(S)/m$ is given by evaluation against a class in $H^2(S,\mu_m)$.
\end{lem}
\begin{proof}
Consider the niveau spectral sequence for \'etale homology
\cite[\S0.3 and Theorem~2.5.4]{JSS14}. Write $S_{(p)}$ for the points
of dimension $p$. Using $\epsilon_m$ to identify the twists
$\Lambda(p)$ and $\Lambda(p-1)$ over each $\kappa(x)$, we obtain
\[
 E^1_{p,q}=\bigoplus_{x\in S_{(p)}}H^{p-q}(\kappa(x),\Lambda(p-1))
       \ \Longrightarrow\ H_{p+q}(S,\Lambda).
\]
In row $q=1$ the differential into column one is the divisor map
\[
 \bigoplus_{x\in S_{(2)}}\kappa(x)^\times/\kappa(x)^{\times m}
       \xrightarrow{\ \mathrm{div}\ }\bigoplus_{x\in S_{(1)}}\Lambda .
\]
Its cokernel is $\CH_1(S)/m$. Since $\dim S\le2$, no higher
differential meets $(1,1)$, and $E^1_{0,2}=0$. Thus
$E^2_{1,1}=E^\infty_{1,1}\hookrightarrow H_2(S,\Lambda)$.
The map sends each integral curve to its fundamental class, so by
\eqref{eq:cycle-functional} it is $\cl_m$ on $\CH_1(S)/m=B_1(S)/m$.
Since $\Lambda$ is injective as a $\Lambda$-module, each character of $B_1(S)/m$
extends to $H_2(S,\Lambda)$. Finite duality identifies the $\Lambda$-dual of
$H_2(S,\Lambda)$ with $H^2(S,\mu_m)$.
\end{proof}

\subsection{Cohomology and homology of pairs}

\begin{defn}\label{def:pair}
A \emph{pair} $(Y,Y_0)$ consists of a morphism $Y_0\to Y$ of
$k$-schemes. A morphism of pairs is a commutative square.

\noindent (1) The relative cohomology group $H^q(Y,Y_0;\Lambda)$ is the
$q$-th cohomology of the complex
\[
 R\Gamma(Y,Y_0;\Lambda)=
 \operatorname{Cone}\bigl(R\Gamma(Y,\Lambda)\longrightarrow
                          R\Gamma(Y_0,\Lambda)\bigr)[-1].
\]
The same definition applies with coefficients $\Lambda(t)$.

\noindent (2) For $Y$ proper and $C\subset Y$ closed, set
\[
 H_i(Y,C;\Lambda)=
 \operatorname{Hom}_\Lambda\bigl(H^i(Y,C;\Lambda),\Lambda\bigr).
\]
Equivalently, for any $t\in\ZZ$ the same dual is
$\operatorname{Hom}_\Lambda(H^i(Y,C;\Lambda(-t)),\Lambda(-t))$.
\end{defn}
Dualizing the cohomology sequence of $(Y,C)$ gives the relative
homology sequence, since $\Lambda$ is injective as a $\Lambda$-module.

For a split polygon $D$, the groups $H^i(D,\Lambda)$ are free over $\Lambda$ by
Proposition~\ref{prop:graph}. The same holds for a smooth projective
genus-one curve. The derived K\"unneth formula
\cite[Tag~0F14(2)]{Sta}, applied to $Y$ and $Y_0$ and then to their
cone, gives in either case
\begin{equation}\label{eq:pair-product}
 H^q\bigl(D\times(Y,Y_0);\Lambda\bigr)=
       \bigoplus_{i+j=q}H^i(D,\Lambda)\otimes_\Lambda H^j(Y,Y_0;\Lambda)
\end{equation}
for finite-type $k$-schemes $Y,Y_0$. We write $\xi^{i,j}$ for the
$(i,j)$-component of $\xi$ and $\boxtimes$ for the exterior product.

\subsection{Cyclic covers and stable maps}\label{sec:moduli}
A stable map can be nonconstant on a rational component that disappears
when one stabilizes the marked curve. We keep the map on its full domain.

\begin{defn}\label{def:stable}
Let $(J,p_1,\ldots,p_r)$ be a proper connected nodal curve with
distinct smooth markings.

\noindent (1) A map $g:J\to X$ is \emph{stable} if each
normalized component $J_j$ on which $g$ is constant satisfies
$2p_a(J_j)-2+n_j>0$, where $n_j$ counts its markings and branches over
nodes.

\noindent (2) The pointed curve is \emph{stable} if its constant map
is stable. If $2p_a(J)-2+r>0$, its \emph{stabilization} is the marked
curve obtained by successively contracting the unstable rational
components after forgetting $g$.
\end{defn}

For twisted curves we follow \cite[\S2.1]{ACV03}. We use ordinary
markings so that all stabilizers occur at nodes. For $G=\ZZ/m$, let
$BG$ denote its classifying stack.
\begin{defn}\label{def:twist}
\noindent (1) A \emph{twisted $G$-cover} of a stable pointed curve
$E$ consists of a twisted curve
$\mathcal E$ with coarse curve $E$ and a representable morphism
$\mathcal E\to BG$. The associated torsor $E'\to\mathcal E$ induces
a map of curves $h:E'\to E$.

\noindent (2) A mark is \emph{ordinary} if its
stabilizer is trivial. A node is \emph{balanced} if the action of its
cyclic stabilizer on the two branch parameters is
$(u,v)\mapsto(\zeta u,\zeta^{-1}v)$ for a generator. The cover is
balanced if each node is balanced.
\end{defn}

\begin{prop}\label{prop:connected-covers}
For $m=\ell^v$ invertible in $k$ and $r\ge1$, the locus of connected
$\ZZ/m$-torsors on smooth genus-one curves with $r$ ordered ordinary marks is geometrically irreducible.
\end{prop}
\begin{proof}
Take the first mark as origin and identify $\ZZ/m$ with $\mu_m$.
A connected torsor on an elliptic curve $E$ then corresponds to a
line bundle of exact order $m$ in $\Pic^0(E)$
\cite[\S3, (14)--(16)]{Pag16}. Rigidifying by the deck group gives
$\mathcal Y_1(m)$, which is geometrically irreducible
\cite[Corollary~4.7.2]{KM85}. Rigidification preserves irreducible
components. Each additional mark varies in the complement of the
previous marks in $E$. The forgetful morphism is therefore smooth
with geometrically integral fibres, and the assertion follows by
induction on $r$.
\end{proof}

Let $(E/T,o_1,\ldots,o_r)$ be a stable $r$-pointed genus-one curve
over a smooth integral $k$-curve $T$, with $r\ge2$. Write
$\overline{\cM}_{1,r}(X,d)$ for the stack of stable maps of $H$-degree
$d$. Stabilization and the family $E/T$ give
\begin{equation}\label{eq:parameter}
 \mathcal P_d=
 \overline{\cM}_{1,r}(X,d)\times_{\overline{\cM}_{1,r}}T .
\end{equation}
An object over $B\to T$ is a stable map $g:J\to X$ over $B$ with
its stabilized marked domain identified with $E_B$. On the universal
curve $\pi:\cC_d\to\mathcal P_d$, let $F:\cC_d\to X$ be evaluation,
$c:\cC_d\to E\times_T\mathcal P_d$ the contraction, and $\sigma$ the
first marked section. Thus $c\sigma=(o_1,1)$. Write $\mathcal H_d$
for the locus where the marked domain is stable.

\begin{prop}\label{prop:fixed-domain}
The fixed-domain stack $\mathcal P_d$ and its universal curve $\cC_d$
are proper over $T$. The locus $\mathcal H_d$ is open, and
\[
 \mathcal H_d\simeq\operatorname{Hom}^d_T(E,X\times T),\qquad
 \cC_d|_{\mathcal H_d}\simeq E\times_T\mathcal H_d .
\]
\end{prop}
\begin{proof}
For a family with domain $J$ over $B$, write $J^{\rm st}$ for the
stabilized marked curve. Since $(J_{B'})^{\rm st}\simeq(J^{\rm st})_{B'}$
for $B'\to B$ \cite[Theorem~3.6]{BM96}, stabilization defines a morphism
to $\overline{\cM}_{1,r}$. The diagonal of $\overline{\cM}_{1,r}$ is proper,
so $\mathcal P_d\to\overline{\cM}_{1,r}(X,d)\times T$ is proper.
The stable-map stack is proper over $k$ \cite[\S2]{AO01}, hence
$\mathcal P_d$ and its universal curve are proper over $T$.

Stability of the marked domain is open. On this locus the contraction
identifies $J$ with $E_B$ over every $B\to T$. The remaining datum is
a morphism $E_B\to X$ of degree $d$, and an automorphism inducing the
identity on $E_B$ is trivial.
\end{proof}
For Artin stacks we use lisse-\'etale cohomology and proper base change
in the form of \cite[Theorem~1.3]{Ols05}.

\section{A covering family of pointed very free maps}\label{sec:one}
In this section, we construct a family of very free maps through a
fixed point whose endpoint evaluation covers $X$ and has geometrically
integral generic fibre. In dimension at least three we also prescribe
the class of the maps modulo $m$ and obtain an embedded member.

\subsection{A single endpoint evaluation}\label{ssec:endpoint-components}
Let $X$ be a smooth projective integral $k$-variety, $x\in X(k)$,
and $H$ a very ample line bundle on $X$. On the scheme
$\operatorname{Hom}^{\rm vf}_x(\PP^1,X)$ of very free maps based at
$x$, write $q(u)=u(\infty)$. The vanishing
$H^1(\PP^1,u^*T_X(-0-\infty))=0$ makes $q$ smooth
\cite[II, Theorem~1.7]{Kol96}. Thus the pointed very free Hom scheme
is smooth, with disjoint open irreducible components. The class
$[u]=u_*[\PP^1]\in B_1(X)$ and the degree $\deg_H u$ are constant
in a connected family.

We shall use the following observation about the generic fibre. If
$Y\to X$ is smooth and dominant with $Y$ integral, the disjoint
components of $Y_{\bar K}$ form one Galois orbit, where $K=k(X)$
\cite[Tag~04KZ(3)]{Sta}. A $K$-morphism $V\to Y_K$ from a nonempty
geometrically irreducible $K$-scheme singles out the component
containing the image of $V_{\bar K}$. This component is Galois invariant,
so $Y_{\bar K}$ is integral.

Consider finitely many families $f_i:\PP^1\times V_i\to X$ of very
free maps based at $x$, with $V_i$ nonempty integral of finite type
over $k$. Write $q_i=f_i(\infty,-)$ and let $\beta_i\in B_1(X)$ be
the common class of its members.

\begin{lem}\label{lem:glue-families}
Assume $\bigcup_i q_i(V_i)=X$ and that some $q_i$ is dominant with
geometrically integral generic fibre. There is a component
$W\subset\operatorname{Hom}^{\rm vf}_x(\PP^1,X)$ whose members have
class $\sum_i\beta_i$ and whose endpoint evaluation is smooth and
surjective with geometrically integral generic fibre.
\end{lem}
\begin{proof}
Take distinct $a_i\in\PP^1(k)\setminus\{0\}$ and let
$\mathcal D\to\AAA^1$ be the blowup of $\PP^1\times\AAA^1$ at the
points $(a_i,0)$, followed by projection. Write $p$ for the section
over $0\in\PP^1$. The special fibre consists of the strict transform
$P$ of $\PP^1\times\{0\}$ and the exceptional curves $E_i$.
On $E_i$ take $0_i=P\cap E_i$ as origin and fix a point $z_i=\infty$.
For $(v_i)\in\prod_iV_i$, let $g:\mathcal D_0\to X$ be constant with
value $x$ on $P$ and equal to $f_i(-,v_i)$ on $E_i$.
In the restriction sequence \eqref{eq:pieces} for $g^*T_X(-p)$, the
quotient on $P$ is $T_{X,x}\otimes\OO_P(-p)$ and the kernel on each
$E_j$ is $f_j(-,v_j)^*T_X(-0_j)$. Twisting further by $-z_i$ changes
only the summand on $E_i$. Since each $f_j(-,v_j)$ is very free, we have
\[
 H^1(\mathcal D_0,g^*T_X(-p))=0,\qquad
 H^1(\mathcal D_0,g^*T_X(-p-z_i))=0 \quad\text{for every }i .
\]

The first vanishing gives smoothness over $\AAA^1$ of the relative
Hom scheme with $g(p)=x$ at these maps. Take the irreducible component
of its smooth locus containing the image of $\prod_iV_i$. Over this
component let $U$ be the open of smooth marks $z\ne p$ for which
$H^1(\mathcal D_t,g^*T_X(-p-z))=0$. By \cite[II, Theorem~1.7]{Kol96} the map
\[
 U\longrightarrow\AAA^1\times X,\qquad (t,g,z)\longmapsto(t,g(z))
\]
is smooth. Set $U^\times=U|_{\AAA^1\setminus\{0\}}$. It is a nonempty
open in the product of an integral scheme with $\PP^1\setminus\{0\}$,
and it is dense in $U$ by smoothness over $\AAA^1$. Hence $U$ is
integral. The image of $U$ contains $\{0\}\times X$, since
$g(z_i)=q_i(v_i)$ and the images of the $q_i$ cover $X$. For each
$y\in X$ this open image meets $\AAA^1_{\kappa(y)}$ in a neighbourhood
of $0$. It follows that $U^\times\to X$ is surjective.

Set $K=k(X)$. Take $i$ such that the generic fibre $V_{i,K}$ of
$q_i$ is geometrically integral. Marking at $z_i$ defines a morphism
\[
 V_{i,K}\times_k\prod_{j\ne i}V_j\longrightarrow U_K
\]
from a nonempty geometrically integral $K$-scheme. By the observation
above, $U_{\bar K}$ and its nonempty open $U^\times_{\bar K}$ are
integral. For $t\ne0$, write $p=[0:1]$ and $z=[1:c]$.
Precomposition by $[a:b]\mapsto[a:b+ca]$
gives a pointed very free map with endpoint $g(z)$. These maps lie
in one component $W$, and $U^\times\to W$ is a morphism over $X$.
Surjectivity of $U^\times\to X$ gives surjectivity of $W\to X$,
and the morphism $U^\times_K\to W_K$ gives geometric integrality of
$W_K$. The class of a smoothing in $B_1(X)$ equals the class
$\sum_i\beta_i$ of the special fibre.
\end{proof}

\begin{prop}\label{prop:onefamily}
If $X$ is separably rationally connected of positive dimension, then
for every $x\in X(k)$ there is an irreducible component
$W\subset\operatorname{Hom}^{\rm vf}_x(\PP^1,X)$ whose endpoint
evaluation is smooth and surjective with geometrically integral
generic fibre. All maps parametrized by $W$ have the same $H$-degree $e>0$.
\end{prop}
\begin{proof}
Fix distinct $z_0,z_\infty\in\PP^2(k)$. Let $F/k$ be a perfect
extension and $y\in X(F)$. The variety $(X\times\PP^2)_F$ is smooth
projective and separably rationally connected of dimension at least three, and $(x,z_0)$ and
$(y,z_\infty)$ are distinct $F$-points. By \cite[Theorem~16]{KS03}
there is a smooth geometrically irreducible family of smooth rational
curves through these points, with tangent pullback still ample after
twisting by the ideal of the two markings. Taking
parametrizations which send $0,\infty$ to the two marks gives a
$\GG_m$-torsor over the family. Projection to $X$ gives a geometrically
integral family of maps from $x$ to $y$. Each map is very free, since
the pullback of $T_X$ is a quotient of the ample tangent pullback
on $X\times\PP^2$.

First take $F=k$. For every $y\in X(k)$ let $V_y$ be the component
of $\operatorname{Hom}^{\rm vf}_x(\PP^1,X)$ containing the family.
Since $q|_{V_y}$ is smooth, $q(V_y)$ is open and contains $y$.
Finitely many such opens cover $X$. Now take $K=k(X)$, $F=K^{\rm perf}$,
and let $y\in X(F)$ be the generic point. Let $V$ be the component
containing the image of the resulting $F$-family. Its generic fibre
$V_K$ is smooth and integral, and remains integral over the purely
inseparable extension $F/K$. Applying the generic-fibre observation
over $F$ to the geometrically integral family mapping to $(V_K)_F$
shows that $V_K$ is geometrically integral. Lemma~\ref{lem:glue-families}
applied to $V$ and the finite cover gives $W$. For a dominant endpoint
evaluation see also \cite[Theorem~3]{Kol03}.
\end{proof}

\subsection{A curve in a prescribed class}
Keep $X,x,H$ as in Section~\ref{ssec:endpoint-components} and fix
$m=\ell^v$. For $n\ge1$ let $\varphi_n:\PP^1\to\PP^1$ be the map
$[a:b]\mapsto[a^n:b^n]$.

\begin{lem}\label{lem:prescribed}
Assume that $X$ is separably rationally connected of dimension at least three. For each
$\beta\in B_1(X)/m$ there is a component $U\subset\operatorname{Hom}^{\rm vf}_x(\PP^1,X)$ of class $\beta$
modulo $m$ containing a closed immersion. Its endpoint evaluation
$U\to X$ is smooth and surjective with geometrically integral generic
fibre.
\end{lem}
\begin{proof}
By \cite[Theorem~1.3]{TZ14}, rational curves generate $\CH_1(X)$.
Given a parametrized rational curve $v$, attach very free curves
$v_1,\ldots,v_h$ as in \cite[Proposition~2.4]{TZ14}. Taking a twist
of degree $-2$ gives a very free smoothing $\widetilde v$ and
$[v]=[\widetilde v]-\sum_j[v_j]$ in $B_1(X)$.
For a very free map $u$, Proposition~\ref{prop:onefamily} gives
a very free map $h$ from $x$ to $u(0)$. Join $h$ to $u$ at $u(0)$
and take a smooth mark on each component, the first mapping to $x$.
On either component the tangent pullback twisted by its mark is
globally generated and has zero $H^1$. Thus evaluation at the node
is surjective, and the normalization sequence gives zero $H^1$ after
twisting by both marks. A smoothing $u'$ fixing the first value is
very free by \eqref{eq:free-marks} and satisfies $[u]=[u']-[h]$.
It follows that very free maps based at $x$ generate $B_1(X)$.

Take pointed very free maps $u_1,\ldots,u_s$ such that
$\sum_i[u_i]=\beta$ modulo $m$, using nonnegative representatives for
the coefficients. For a family $f$ as in Proposition~\ref{prop:onefamily},
each member $f_w$ satisfies
\[
 (f_w\circ\varphi_m)(\infty)=f_w(\infty),\qquad
 [f_w\circ\varphi_m]=m[f_w].
\]
Apply Lemma~\ref{lem:glue-families} to the $u_i$ and the family
$f_w\circ\varphi_m$. We obtain a component $U_0$ of class $\beta$
modulo $m$ with smooth surjective endpoint map and geometrically
integral generic fibre.

Let $U$ be the component containing the image of
$U_0\to\operatorname{Hom}^{\rm vf}_x(\PP^1,X)$, $u_0\mapsto
u_0\circ\varphi_{m+1}$. This morphism preserves endpoints, so $U\to X$
is surjective. On the generic fibres, the morphism from $(U_0)_K$ gives
geometric integrality of $U_K$ by Section~\ref{ssec:endpoint-components},
where $K=k(X)$. The maps in $U$ have class $(m+1)\beta=\beta$ modulo $m$.
For $u=u_0\circ\varphi_{m+1}$ each summand of $u^*T_X$ has degree
at least $m+1$. Hence $H^1(\PP^1,u^*T_X(-0-L))=0$ for every
length-two subscheme $L\subset\PP^1$. Since $\dim X\ge3$, the
fixed-point embedding criterion \cite[II, (1.8.2)]{Kol96} gives a
closed immersion in $U$.
\end{proof}

Given a very free closed immersion $i:(\PP^1,0)\hookrightarrow(X,x)$,
set $C=i(\PP^1)$ and $V=\operatorname{Hom}_2((\PP^1,0),(C,x))$.
The scheme $V$ is an open subset of the projective linear space of
pairs of binary quadrics with fixed value at $0$, hence integral.
Composition with $C\hookrightarrow X$ takes $V$ into a unique component
$W$ of the pointed very free Hom scheme. Its members have degree
$2\deg_H i$. Write $q_C$ and $q$ for the endpoint evaluations
\[
 \begin{tikzcd}[column sep=large]
 V \arrow[r] \arrow[d,"q_C"'] & W \arrow[d,"q"] \\
 C \arrow[r,hook] & X .
 \end{tikzcd}
\]

\begin{prop}\label{prop:compatible}
Assume that $X$ is separably rationally connected of dimension at least three. For every
$\beta\in B_1(X)/m$ there is a very free closed immersion
$i:(\PP^1,0)\hookrightarrow(X,x)$ of class $\beta$ modulo $m$ such
that $q_C:V\to C$ and $q:W\to X$ are smooth surjections with
geometrically integral generic fibres.
\end{prop}
\begin{proof}
By Lemma~\ref{lem:prescribed}, take a component $U$ of class $\beta$
modulo $m$ with smooth surjective endpoint map and geometrically
integral generic fibre. Take a closed immersion $i\in U(k)$.
In the coordinates on $C$ given by $i$, fixing the value at $\infty$
imposes one linear condition independent of the condition at $0$.
Each geometric fibre of $q_C$ is thus open in a projective linear
space. The fibre over $0$ contains $[ab:a^2+b^2]$. For any other
value take $[a^2:b^2]$ followed by an automorphism of $\PP^1$ fixing
$0$ and sending $\infty$ to that value. Thus every geometric fibre is
nonempty and integral. Smoothness follows from
$H^1(\PP^1,\OO(4)(-0-\infty))=0$.

Precomposition by $\varphi_2$ takes $U$ into $W$, since $U$ is
connected and $i\circ\varphi_2\in W$. The resulting morphism $U\to W$
over $X$ shows that $W\to X$ is surjective. Its generic fibre is
geometrically integral by the observation in Section~\ref{ssec:endpoint-components}
applied to $U_{k(X)}\to W_{k(X)}$.
\end{proof}

\section{Evaluation on a family of polygons}\label{sec:cusps}
In this section, we use two special fibres of a cyclic cover to
compute the components of an evaluation class of curve degree one.
They have bidegree $(1,1)$ in absolute cohomology and $(1,2)$ in relative cohomology.

\subsection{Two special fibres of a cyclic cover}
Fix $r\ge2$. On a polygon write $(j,z)$ for the point of coordinate
$z$ on the $j$-th normalized component. Orient the circuit by increasing
$j$. We use two covers of $D_r$, one of degree $m$ on the dual graph and one
of degree $m$ on each normalized component.

\begin{lem}\label{lem:modular}
There is a finite map $h:E'\to E$ of proper flat families of
geometrically connected nodal curves over a smooth integral $k$-curve
$T$, with distinct $a,b\in T(k)$, whose fibres at $a,b$ are
\begin{equation}\label{eq:covers}
 \begin{aligned}
 h_a:D_{rm}&\longrightarrow D_r,&(j,z)&\longmapsto(j\bmod r,z),\\
 h_b:D_r&\longrightarrow D_r,&(j,z)&\longmapsto(j,z^m).
 \end{aligned}
\end{equation}
Over a dense open of $T$, $h$ is a connected cyclic \'etale cover of
smooth genus-one curves. The curve $E/T$ has $r$ ordered ordinary
markings, one on each component over $a$ and $b$.
\end{lem}
\begin{proof}
Fix a generator of $G=\ZZ/m$ and a primitive $m$-th root of unity
$\zeta\in k$. On $D_{rm}$ let the generator act by
$(j,z)\mapsto(j+r,z)$. The action is free and the quotient is
$h_a:D_{rm}\to D_r$. On $D_r$ let the generator act by
$(j,z)\mapsto(j,\zeta z)$. At the node $\infty_j=0_{j+1}$ the two
parameters are $1/z_j$ and $z_{j+1}$, on which the characters are
$\zeta^{-1}$ and $\zeta$. Hence $D_r\to[D_r/G]$ is a balanced torsor,
and its map on coarse curves is $h_b$. In each quotient take one
ordinary marking on each component.

The two marked covers define points of the proper stack of balanced
twisted maps to $BG$ \cite[Theorem~2.1.7 and \S4.3]{ACV03}.
At each point the nodes admit simultaneous smoothing
\cite[Theorem~3.0.2 and Corollary~3.0.5]{ACV03}. At either point
the covering curve is a reduced connected polygon, so $h^0(\OO)=1$.
By semicontinuity the nearby smooth covering curves are geometrically
connected. Proposition~\ref{prop:connected-covers} therefore puts
both points in the closure of the same irreducible locus of smooth
connected covers.

Let $\mathcal Z$ be this closure with its reduced structure. By
\cite[Theorem~1.1]{Ols05} there is a proper surjection to $\mathcal Z$
from a quasi-projective scheme. Take a reduced irreducible component
which dominates $\mathcal Z$. This component is proper and quasi-projective over $k$, hence projective.
Its image is all of $\mathcal Z$. Take lifts of both special points
and of a point of the smooth-cover locus. By \cite[Corollary~1.9]{CP16} there is an
integral curve through these three lifts. On its normalization take
points $a,b$ over the specified covers. Remove the remaining points
outside the smooth-cover locus and denote the resulting curve by $T$.
Pulling back the universal twisted cover to $T$ gives the two families
of curves. The induced map $h:E'\to E$ is proper with finite geometric
fibres and hence is finite.
\end{proof}

\smallskip
\noindent\textbf{Setting.}
For each $(m,r)$ fix a marked cover $h:E'\to E$ over $(T,a,b)$ with
the two specified fibres. Write $\bar\eta$ for a geometric generic point of $T$ and
$o_1,\ldots,o_r$ for the sections of $E/T$. For $Z\to E$ write
$Z'=Z\times_EE'$ and $u:Z'\to Z$ for projection. For $X$ smooth
projective with very ample $H$ we use the fixed-domain stack $\mathcal P_d$ and its
open $\mathcal H_d$ from Section~\ref{sec:moduli}.

Let $\gamma_s\in H^1(D_s,\Lambda)$ take value $1$ on the oriented circuit.
By Proposition~\ref{prop:graph}, the graph and component-degree
calculations are
\begin{equation}\label{eq:graphs}
 \begin{aligned}
 h_a^*\gamma_r&=m\gamma_{rm}=0,&
 h_a^*(x_i)_i&=(x_{j\bmod r})_{j\in\ZZ/(rm)},\\
 h_b^*\gamma_r&=\gamma_r,& h_b^*(x_i)_i&=(m x_i)_i=0 .
 \end{aligned}
\end{equation}
Here $(x_i)_i$ are the traces of a class in $H^2(D_r,\mu_m)$.

\subsection{The normalized class over the first special point}
Let $P$ be an algebraic stack of finite type over a smooth integral
$k$-curve $T$ with geometric generic point $\bar\eta$.
Let $\pi:Z\to P$ be proper and
representable with section $\sigma$, and let $u:Z'\to Z$ be a
$P$-morphism with $\pi'=\pi u$ proper. For a closed substack $P_0$
of $P$, write $Z_0=\pi^{-1}P_0$ and $Z'_0=(\pi')^{-1}P_0$.
At $a\in T(k)$ set $j_a:P_a\setminus P_{0,a}\hookrightarrow P_a$.
By proper base change, the direct image on $P_a$ of the shifted
restriction cone for $(Z_a,Z_{0,a})$ is $(j_a)_!j_a^*R(\pi_a)_*\Lambda$.
The functor $(j_a)_!j_a^*$ is exact. Write $F^\bullet$ for the
filtration of the resulting Leray spectral sequence
\begin{equation}\label{eq:rel-leray}
 E_2^{s,t}=H^s(P_a,(j_a)_!j_a^*R^t(\pi_a)_*\Lambda)
              \ \Longrightarrow\ H^{s+t}(Z_a,Z_{0,a};\Lambda).
\end{equation}

\begin{lem}\label{lem:marked-filtration}
Assume that $Z'$ is proper over $T$, that $\sigma_a$ lifts to a
section of $\pi'_a$, and that on $P_a$
\[
 \Lambda\xrightarrow{\sim}(\pi'_a)_*\Lambda,\qquad
 u_a^*=0:R^1(\pi_a)_*\Lambda\longrightarrow R^1(\pi'_a)_*\Lambda.
\]
If $\lambda\in H^j(Z,Z_0;\Lambda)$ satisfies $\sigma^*\lambda=0$ and
$\lambda_a\in F^{j-1}$, $j\ge1$, then $u^*\lambda$ restricts to zero
on the fibre pairs over $a$ and $\bar\eta$.
\end{lem}
\begin{proof}
Consider the pullback by $u_a$ in the spectral sequence
\eqref{eq:rel-leray}. The map on $R^1$ is zero, so the induced map on
$E_2^{j-1,1}$ is zero. Since $\lambda_a\in F^{j-1}$, it follows that
$u_a^*\lambda_a\in F^j$. The isomorphism $\Lambda\simeq(\pi'_a)_*\Lambda$
identifies $F^j$ with the image of $(\pi'_a)^*$. Take
$\theta\in H^j(P_a,P_{0,a};\Lambda)$ such that $u_a^*\lambda_a=(\pi'_a)^*\theta$,
and let $\sigma'_a$ be a lift of $\sigma_a$. Then
\[
 \theta=(\sigma'_a)^*(\pi'_a)^*\theta
        =(\sigma'_a)^*u_a^*\lambda_a=\sigma_a^*\lambda_a=0 .
\]

Let $g:Z'\to T$ and $g_0:Z'_0\to T$ be the structure maps. Both are
proper, since $Z'_0$ is closed in $Z'$. Set
$K=\operatorname{Cone}(Rg_*\Lambda\to Rg_{0*}\Lambda)[-1]$. The edge map takes
$u^*\lambda$ to a section of $\mathcal H^j(K)$ whose value at each
geometric point $t$ is $(u^*\lambda)_t\in H^j(Z'_t,Z'_{0,t};\Lambda)$ by
proper base change \cite[Theorem~1.3]{Ols05}. This section has zero
germ at $a$, so it vanishes on an \'etale neighbourhood of $a$.
That neighbourhood contains a geometric point above the generic
point of $T$, which gives $(u^*\lambda)_{\bar\eta}=0$.
\end{proof}

For the absolute calculation take $m=\ell$. On the universal curve
$\pi:\cC\to\mathcal P$ of an open and closed $\mathcal P\subset\mathcal P_d$,
let $F$ be evaluation and $\sigma$ the first marked section. Put
\begin{equation}\label{eq:normalized}
 \lambda_\alpha=F^*\alpha-\pi^*(F\sigma)^*\alpha,\qquad
 \sigma^*\lambda_\alpha=0,\qquad \alpha\in H^2(X,\mu_\ell).
\end{equation}
For $d=2e$, let $\mathcal T_\alpha\subset\mathcal P_{2e}$ be the locus
where the total trace $\tau_{F,\alpha}$ is zero.

\begin{lem}\label{lem:trace-locus}
If $\alpha\in B_{\ell,e}(X,H)$, then $\mathcal T_\alpha$ is open
and closed and contains every map whose normalized components are
rational of degree at most $e$. For each geometric map $g:J\to X$
in $(\mathcal T_\alpha)_a$, the pullback of $\alpha$ vanishes on
every normalized component of $J$.
\end{lem}
\begin{proof}
On a smooth atlas of $\mathcal P_{2e}$ the total trace is locally
constant by Proposition~\ref{prop:constancy}. Its two pullbacks to the
fibre product of the atlas with itself agree by the same proposition,
so $\mathcal T_\alpha$ is open and closed. On the scheme of maps
$\PP^1\to X$ of degree at most $e$, the trace vanishes at every
$k$-point by the definition of $B_{\ell,e}(X,H)$. Local constancy
gives vanishing at every geometric point. Summing over the normalized
components proves the first assertion.

For a geometric map $g:J\to X$ in $(\mathcal T_\alpha)_a$, all
normalized components are rational. Their degrees sum to $2e$.
If one component has degree greater than $e$, every other component
has trace zero, and $\tau_{g,\alpha}=0$ forces its trace to vanish as
well. Thus every component has trace zero. Since
$\Tr_{\PP^1}:H^2(\PP^1,\mu_\ell)\to\ZZ/\ell$ is an isomorphism,
$\alpha$ pulls back to zero on each of them.
\end{proof}

\begin{prop}\label{prop:first}
Let $\mathcal P\subset\mathcal P_d$ be open and closed. If
$\alpha\in H^2(X,\mu_\ell)$ pulls back to zero on every normalized
component of every geometric map in $\mathcal P_a$, then the
normalized evaluation class $u^*\lambda_\alpha$ on
$\cC'=\cC\times_EE'$ restricts to zero over $a$ and $\bar\eta$.
\end{prop}
\begin{proof}
Fix an identification $\mu_\ell\simeq\FF_\ell$. For a geometric point
of $\mathcal P_a$ let $J$ be the domain of its map to $X$. The pullback
of $\alpha$ to each normalized component of $J$ is zero. By
Proposition~\ref{prop:graph} it is zero on $J$, and the term pulled
back from the marked section also restricts to zero on $J$. Thus
the image of $(\lambda_\alpha)_a$ in $H^0(\mathcal P_a,R^2\pi_{a*}\FF_\ell)$
is zero. In particular $(\lambda_\alpha)_a\in F^1$.

The contraction $J\to D_r$ removes rational trees and contracts
chains along the circuit. Thus $J\times_{D_r}D_{r\ell}$ is connected
and its circuit maps to the circuit of $J$ with degree $\ell$.
By \eqref{eq:graphs} and proper base change, the unit on $R^0$ is
an isomorphism and $u_a^*$ on $R^1$ is zero. Take a
point above $o_1(a)$ to lift $\sigma_a$. Since $\sigma^*\lambda_\alpha=0$,
Lemma~\ref{lem:marked-filtration} with $j=2$ and $P_0=\varnothing$
gives the two vanishings.
\end{proof}

\subsection{The relative class in degree three}
Fix $r=2$, $m=\ell^v$, a smooth closed curve $C\subset X$, and a
positive $H$-degree $d$. Let $P$ and $Z$ be the coarse spaces of
$\mathcal P_d$ and its universal curve, respectively \cite{KM97}.
Denote the induced maps by $\pi:Z\to P$, $F:Z\to X$, $c:Z\to E$,
and $\sigma:P\to Z$, and put $\pi'=\pi u:Z'\to P$. Write
\[
 P_C=\{(J,g):g(J)\subset C\}_{\rm red},\qquad
 Z_C=(\pi^{-1}P_C)_{\rm red},\qquad
 Z'_C=(Z_C\times_EE')_{\rm red}.
\]
The locus $P_C$ is closed by properness of the stack of maps to $C$
of fixed ambient degree, and $F|_{Z_C}$ factors through $C$. To put
the normalized class in $F^2$, we shall restrict its image in $F^1/F^2$
to curves in $P_a$.

\begin{lem}\label{lem:curve-restriction}
Let $P$ be projective over an algebraically closed field $k$ and
$\mathcal L$ a finite constructible
abelian \'etale sheaf. A class in $H^1(P,\mathcal L)$ is zero if its
restriction to every closed reduced $D\subset P$ with $\dim D\le1$
is zero.
\end{lem}
\begin{proof}
Let $\mathcal T$ be the $\mathcal L$-torsor representing the given
class. It suffices to construct a section of $\mathcal T$ on $P$.
Since $\mathcal T$ is constructible, there are finite morphisms
$p_i:P_i\to P$ with $P_i$ integral, finite sets $L_i$, and an inclusion
\[
 \mathcal T\hookrightarrow\mathcal A=\prod_i(p_i)_*\underline{L_i}
\]
by \cite[Expos\'e~IX, Proposition~2.14(ii) and Remarques~2.14.2]{AGV73}.
Take a finite stratification of $P$ by connected strata on which
$\mathcal T$ and $\mathcal A$ are locally constant. Take a finite
set $J$ of closed points meeting each stratum and each $p_i(P_i)$.
Since $P_i$ is projective integral, there is a connected closed
$D_i\subset P_i$ of dimension at most one containing $p_i^{-1}(J)_{\rm red}$.
For $\dim P_i\le1$ take $D_i=P_i$. For $\dim P_i\ge2$ this follows
from \cite[Corollary~1.9]{CP16}.

Set $D=(J\cup\bigcup_i p_i(D_i))_{\rm red}$. By hypothesis, take
$s\in\mathcal T(D)$. By finite base change its $i$-th coordinate is
a locally constant function $p_i^{-1}(D)\to L_i$. Its restriction
to $D_i$ is constant, say with value $a_i$. In particular it is $a_i$
at every point above $J$. The constant functions $a_i$ on $P_i$
define a section $\widetilde s\in\mathcal A(P)$ which agrees with $s$
at each point of $J$. On each stratum the locus where $\widetilde s$
belongs to $\mathcal T$ is open and closed. It contains a point of
$J$ and thus equals the whole stratum. Hence $\widetilde s\in\mathcal T(P)$.
\end{proof}

The contraction $c$ induces $c_p:Z_p\to D_2$ for each geometric point
$p\in P_a$. We use this map to compute pullback on $R^1(\pi_a)_*\Lambda$.

\begin{lem}\label{lem:coarse-graph}
For the graph cover $h_a:D_{2m}\to D_2$ and the coarse universal
curve $\pi:Z\to P$, the unit $\Lambda\to(\pi'_a)_*\Lambda$ is an isomorphism and
$u_a^*:R^1(\pi_a)_*\Lambda\to R^1(\pi'_a)_*\Lambda$ is zero.
\end{lem}
\begin{proof}
Take a geometric point $p\in P_a$ and a representative with domain
$J$. Let $G$ be its finite group of geometric automorphisms over the
marked $D_2$. On geometric points the map $J\to Z_p$ is the quotient
by $G$, also after extension of the algebraically closed ground field.
Hence $J/G\to(Z_p)_{\rm red}$ is proper and universally bijective.
This finite universal homeomorphism induces an equivalence of \'etale
sites \cite[Tag~04DZ]{Sta}, also for nonreduced stabilizer group schemes.

Consider the composite
\[
 H^1(D_2,\Lambda)\xrightarrow{c_p^*} H^1(Z_p,\Lambda)=H^1(J/G,\Lambda)
                      \longrightarrow H^1(J,\Lambda).
\]
Contracting rational trees and subdividing the circuit preserve graph
cohomology, so the composite is an isomorphism. To see that the last
map is injective, take a $\Lambda$-torsor on $J/G$ trivial on $J$. Fix a
value above the first marking. Since $J$ is connected, its trivialized
torsor has exactly one section with this value. Each element of $G$
fixes the marking and preserves that section. The resulting map from
$J$ to the torsor factors through $J/G$, giving a section there. It
follows that $c_p^*$ is an isomorphism.

The class of the cyclic cover $D_{2m}\to D_2$ has order $m$, hence
so does its pullback to $Z_p$. Thus $Z'_p$ is connected. Moreover
$u_p^*c_p^*$ factors through $h_a^*:H^1(D_2,\Lambda)\to H^1(D_{2m},\Lambda)$,
which is zero by \eqref{eq:graphs}. Since $c_p^*$ is surjective,
$u_p^*$ is zero. Proper base change identifies these two fibre
computations with the asserted maps on $R^0$ and $R^1$.
\end{proof}

Both $F:Z\to X$ and $F\sigma\pi:Z\to X$ carry $Z_C$ into $C$.
For $\xi\in H^3(X,C;\Lambda)$ set
\[
 \lambda_\xi=F^*\xi-\pi^*(F\sigma)^*\xi\in H^3(Z,Z_C;\Lambda).
\]

\begin{prop}\label{prop:relative-first}
If $\xi\in H^3(X,C;\Lambda)$ restricts to zero on $(S,C)$ for every
closed reduced $C\subset S\subset X$ of dimension at most two, then
$u^*\lambda_\xi\in H^3(Z',Z'_C;\Lambda)$ restricts to zero on the fibre
pairs over $a$ and $\bar\eta$.
\end{prop}
\begin{proof}
Set $\lambda=(\lambda_\xi)_a$ and
$\mathcal L=(j_a)_!j_a^*R^2(\pi_a)_*\Lambda$, where
$j_a:P_a\setminus P_{C,a}\hookrightarrow P_a$. The fibres of $\pi_a$
have dimension one, so $R^3(\pi_a)_*\Lambda=0$ and $\lambda\in F^1$. In
bidegree $(1,2)$ there is no incoming differential. Hence
\[
 F^1/F^2=E_\infty^{1,2}\hookrightarrow E_2^{1,2}=H^1(P_a,\mathcal L).
\]
Let $\kappa$ be the image of $\lambda$ under this map.

For a closed reduced $D\subset P_a$ of dimension at most one set
$Z_D=Z_a\times_{P_a}D$ and $S_D=(F(Z_D)\cup C)_{\rm red}$.
Since $Z_D$ is proper of dimension at most two, $S_D$ is closed
of dimension at most two. Both $F$ and $F\sigma\pi$ on the pair
over $D$ factor through $(S_D,C)$ after reduction. Thus
$\xi|_{(S_D,C)}=0$ gives $\lambda|_{(Z_D,Z_D\cap Z_C)}=0$.
By proper base change the coefficient sheaf over $D$ is
$\mathcal L|_D$. Functoriality of the Leray filtration then gives
$\kappa|_D=0$. Write $\overline M_{1,2}(X,d)$ for the coarse stable-map space.
The map $P\to\overline M_{1,2}(X,d)\times T$
is proper and quasi-finite, since a stable pointed curve has finitely
many identifications with $E_t$. This map is finite, and
$\overline M_{1,2}(X,d)$ is projective over $k$ \cite[\S2]{AO01}. Hence $P_a$ is projective.
Lemma~\ref{lem:curve-restriction} gives $\kappa=0$, so $\lambda\in F^2$.

The pairs $(Z,Z_C)$ and $(Z',Z'_C)$ are proper over $T$.
The definition gives $\sigma^*\lambda_\xi=0$, and a point above
$o_1(a)$ lifts $\sigma_a$ to $Z'_a$. The two direct-image hypotheses
of Lemma~\ref{lem:marked-filtration} hold by Lemma~\ref{lem:coarse-graph}.
Applying Lemma~\ref{lem:marked-filtration} with $j=3$ and $P_0=P_C$ gives the assertion.
\end{proof}

\subsection{Specialization at the second point}
At $b$ we specialize on the smooth locus of the fixed-domain Hom
scheme. Let $T_0$ be a strictly henselian excellent trait with
algebraically closed residue field, closed point $s$, and geometric
generic point $\bar t$. Let
$L\to T_0$ be a proper flat curve with smooth geometrically connected
genus-one generic fibre and special fibre a split polygon $D$. Let
$Q=(M,M_0)$ be a morphism $M_0\to M$ of smooth separated finite-type
$T_0$-schemes. The choice $M_0=\varnothing$ gives the absolute case.
Take $\Lambda=\ZZ/\ell^v$ with $\ell$ invertible on $T_0$.

\begin{lem}\label{lem:special}
If $\zeta\in H^j(L\times_{T_0}Q;\Lambda)$ vanishes on the geometric
generic fibre, then its special restriction has zero component in
$H^1(D,\Lambda)\otimes_\Lambda H^{j-1}(Q_s;\Lambda)$.
\end{lem}
\begin{proof}
Set $Y=L\times_{T_0}Q$. Write $R\Psi_L\Lambda$ for the nearby cycles
complex on $D$. For $M_i=M,M_0$ the projection $L\times_{T_0} M_i\to L$
is smooth, so its special-fibre projection pulls $R\Psi_L\Lambda$ back
to the nearby cycles complex for $L\times_{T_0}M_i$. Taking the
relative cone for $M_0\to M$ gives the specialization square
\cite[Expos\'e~XIII, (2.1.7.2) and (2.1.8.5)]{DK73}
\[
 \begin{tikzcd}[column sep=large]
 H^j(Y;\Lambda)\arrow[r]\arrow[d] & H^j(Y_{\bar t};\Lambda)\arrow[d]\\
 H^j(Y_s;\Lambda)\arrow[r] & H^j(Y_s;\pr_D^*R\Psi_L\Lambda).
 \end{tikzcd}
\]
Since $L$ is proper, $R\Gamma(D,R\Psi_L\Lambda)\simeq R\Gamma(L_{\bar t},\Lambda)$.
By the K\"unneth formula with proper factor $D$
\cite[Tag~0F14(2)]{Sta}, the lower arrow is induced by the
specialization map on $R\Gamma(D,\Lambda)$ tensored with the identity on
$R\Gamma(Q_s;\Lambda)$. The cohomology of each curve complex is free over
$\Lambda$. Hence the component of the lower arrow in bidegree $(1,j-1)$ is
$\operatorname{sp}_L^1\otimes1$, where
$\operatorname{sp}_L^1:H^1(D,\Lambda)\to H^1(L_{\bar t},\Lambda)$. Since
$\zeta_{\bar t}=0$, commutativity gives
$(\operatorname{sp}_L^1\otimes1)(\zeta_s^{1,j-1})=0$.

Let $\gamma$ generate $H^1(D,\Lambda)=\Lambda$. Its character $\pi_1(D)\to \Lambda$
is surjective. The specialization $\pi_1(L_{\bar t})\to\pi_1(D)$
is surjective by \cite[Tag~0C0P]{Sta}, so $\operatorname{sp}_L^1(\gamma)$
has order $\ell^v$ in $H^1(L_{\bar t},\Lambda)\simeq \Lambda^2$, so one of its
coordinates is a unit. Dividing that coordinate projection by its
value on $\operatorname{sp}_L^1(\gamma)$ splits $\operatorname{sp}_L^1$.
Tensoring the splitting with $H^{j-1}(Q_s;\Lambda)$ gives $\zeta_s^{1,j-1}=0$.
\end{proof}

Over the strict henselization of $T$ at $b$, suppose a smooth pair
$Q=(M,M_0)$ carries evaluation $\Phi$ on $E$. For an absolute or
relative class $\upsilon$ of degree $j$, put $\Phi_o=\Phi|_{o_1}$ and
$\zeta=(h\times1)^*(\Phi^*\upsilon-\pr_Q^*\Phi_o^*\upsilon)$.
The term from $\Phi_o$ has curve degree zero. Since $h_b^*$ fixes
$\gamma_r$, Lemma~\ref{lem:special} applied to $E'$ gives
\begin{equation}\label{eq:second-circuit}
 \zeta_{\bar\eta}=0\quad\Longrightarrow\quad
 0=\zeta_b^{1,j-1}=(h_b^*\otimes1)(\Phi_b^*\upsilon)^{1,j-1}
 \quad\Longrightarrow\quad(\Phi_b^*\upsilon)^{1,j-1}=0 .
\end{equation}

For $m=\ell$ and $r\ge2$, let $\mathcal P\subset\mathcal P_d$ be
open and closed and let $M$ be the smooth locus of $\mathcal P\cap\mathcal H_d$
over $T$. On $D_r\times M_b$ write $v$ for evaluation and $v_o=v(o_1(b),-)$.
For the $i$-th normalized component $P_i$, let $\omega_i\in H^2(D_r,\mu_\ell)$
have trace $1$ on $P_i$ and $0$ on the others. For $\alpha\in H^2(X,\mu_\ell)$,
let $t_i\in H^0(M_b,\FF_\ell)$ be the function with value
$\Tr_{P_i}((v_z|_{P_i})^*\alpha)$ at each geometric point $z$.

\begin{cor}\label{cor:polygon-evaluation}
Assume that $\alpha\in H^2(X,\mu_\ell)$ pulls back to zero on every
normalized component of every geometric map in $\mathcal P_a$. On
$D_r\times M_b$ the evaluation class is
\begin{equation}\label{eq:polygon-evaluation}
 v^*\alpha=\pr_{M_b}^*v_o^*\alpha+\sum_i\omega_i\boxtimes t_i .
\end{equation}
\end{cor}
\begin{proof}
Proposition~\ref{prop:first} gives generic vanishing on $M$ for the
normalized class. Apply \eqref{eq:second-circuit} with
$Q=(M,\varnothing)$ and $\upsilon=\alpha$ to obtain $(v^*\alpha)^{1,1}=0$.
Restriction to $o_1(b)\times M_b$ gives $v_o^*\alpha$ in bidegree
$(0,2)$, and the traces $t_i$ give the coefficients in bidegree $(2,0)$.
These are the two terms in \eqref{eq:polygon-evaluation}. Pullback
along $D_r\times B\to D_r\times M_b$ gives the formula over $B$.
\end{proof}

\subsection{Evaluation on a pair of pointed maps}\label{ssec:two-gon}
Take $r=2$, $m=\ell^v$ and a smooth closed rational curve
$C\subset X$ with $x\in C(k)$. Let $W$ parametrize very free maps to $X$ of
$H$-degree $e$ based at $x$, and $V$ very free maps to $C$ based at
$x$. Suppose $V\to W$ is compatible with composition with $C\hookrightarrow X$.
Form $W^{[2]}=W\times_X W$ and $V^{[2]}=V\times_C V$ using evaluation
at $\infty$. Glue each pair at $0$ and at $\infty$. In the cyclic
coordinates of $D=D_2$ this amounts to inverting the coordinate on
the second component. Evaluation gives a morphism of pairs
\begin{equation}\label{eq:evaluation-pair}
 \Phi:D\times(W^{[2]},V^{[2]})\longrightarrow(X,C).
\end{equation}
On the two normalized components write $g_1,g_2$ for the restrictions
of any geometric member $g:D\to Y$, with $Y=X$ or $C$. Restriction
to the second component has kernel $g_1^*T_Y(-0-\infty)$ on the first.
As both maps are very free, the resulting exact sequence gives
\begin{equation}\label{eq:smooth-polygon}
 H^1(D,g^*T_Y)=0 .
\end{equation}
The fixed-domain Hom scheme over $T$ is therefore smooth at $g$
\cite[II, Theorem~1.7]{Kol96}.

\begin{prop}\label{prop:relative-polygon}
Let $\Phi$ be evaluation on the two-gons of the pointed very free
families on $C$ and $X$. If $\xi\in H^3(X,C;\Lambda)$ vanishes on $(S,C)$ for every
closed reduced $C\subset S\subset X$ of dimension at most two, then
\[
 (\Phi^*\xi)^{1,2}=0\quad\text{in }
 H^1(D,\Lambda)\otimes_\Lambda H^2(W\times_X W,V\times_C V;\Lambda).
\]
\end{prop}
\begin{proof}
Let $M$ be the smooth locus over $T$ of
$\operatorname{Hom}^{2e}_T(E,X\times T)$. In the smooth locus of the
Hom scheme for maps to $C$ of the same ambient degree, take $M_0$
to be the inverse image of $M$. Composition with $C\hookrightarrow X$
gives a morphism $(M,M_0)\to(P,P_C)$. Let $\Phi_E$ be the evaluation
on $E\times_T(M,M_0)$ and set $\Phi_o=\Phi_E|_{o_1}$. Pulling back the
class of Proposition~\ref{prop:relative-first} gives
\[
 \left.(h\times1)^*(\Phi_E^*\xi-\pr^*\Phi_o^*\xi)\right|_{\bar\eta}=0,
\]
where $\pr$ is projection to $(M,M_0)$. By \eqref{eq:second-circuit}
we obtain $(\Phi_{E,b}^*\xi)^{1,2}=0$. The vanishing
\eqref{eq:smooth-polygon} gives a morphism
$(W^{[2]},V^{[2]})\to(M_b,M_{0,b})$ classifying the two-gons.
Its pullback is $(\Phi^*\xi)^{1,2}=0$.
\end{proof}

\section{Descent along endpoint evaluation}\label{sec:descent}
In this section, we identify the coefficient of the circuit class on
a two-gon with the difference of the two pullbacks on $W\times_X W$.
We use this identification for descent in degrees two and three.

\subsection{The endpoint spectral sequence}
Consider a commutative square $V\to W$ over $C\to X$ of smooth
integral finite-type $k$-schemes. Assume that $q:W\to X$ and
$q_C:V\to C$ are smooth surjections with geometrically integral
generic fibres. We also allow $V=C=\varnothing$, when only $q$
occurs. For $j\ge1$ set
\[
 Q_j=(W^{[j]},V^{[j]})=(W^{\times_X j},V^{\times_C j}).
\]
Lemma~\ref{lem:powers} gives smoothness and integrality of each
nonempty fibre power. Since smooth surjections have \'etale local
sections \cite[Tag~055U]{Sta}, their augmented \v Cech nerves are
locally split and compute cohomology on $X$ and $C$. Taking the
cone of restriction from the first nerve to the second gives
\begin{equation}\label{eq:two-nerves}
 E_1^{a,b}=H^b(Q_{a+1};\Lambda)\quad\Longrightarrow\quad H^{a+b}(X,C;\Lambda).
\end{equation}
When $C=\varnothing$, the row $b=0$ is constant with value $\Lambda$, so
$E_2^{a,0}=0$ for $a>0$. In total degree two this gives
\[
 \ker\!\left[H^2(X,\Lambda)\to H^2(W,\Lambda)\right]
 \lhook\joinrel\longrightarrow
 \frac{H^1(W^{[2]},\Lambda)}
      {\operatorname{im}\!\left(p_1^*-p_2^*:H^1(W,\Lambda)\to H^1(W^{[2]},\Lambda)\right)},
\]
where $p_1,p_2:W^{[2]}\to W$ are the projections. Indeed, the kernel
is $F^1$, $F^2=0$, and $F^1/F^2=E_\infty^{1,1}$ embeds in $E_2^{1,1}$.
The latter is a subgroup of the quotient on the right.

\begin{lem}\label{lem:nerve}
For $C\ne\varnothing$ the relative \v Cech spectral sequence of
$W\to X$ and $V\to C$ has $E_2^{2,1}=E_2^{3,0}=0$.
\end{lem}
\begin{proof}
Since $W^{[j]}$ and $V^{[j]}$ are connected, restriction on $H^0$
is the identity of $\Lambda$. The sequence of the pair gives $H^0(Q_j;\Lambda)=0$
and $H^1(Q_j;\Lambda)\hookrightarrow H^1(W^{[j]},\Lambda)$. In particular
$E_2^{3,0}=0$. For $E_2^{2,1}$ use the normalized complex of the
cosimplicial modules $H^1(Q_j;\Lambda)$ \cite[Tag~019H]{Sta}. The term in
cosimplicial degree two restricts to zero along both partial diagonals.

Let $\eta\in H^1(W^{[3]},\Lambda)$ vanish on these diagonals. Set $K=k(X)$
and $F=W_{\bar K}$. By the prime-to-characteristic K\"unneth formula
for fundamental groups \cite[Proposition~4.7]{Org03}, we may write
$\eta|_{F^3}=(a,b,c)$ with $a,b,c\in H^1(F,\Lambda)$. The pullbacks along
the two diagonals are
\[
 (a+b,c)=(0,0),\qquad (a,b+c)=(0,0).
\]
Thus $a=b=c=0$. By Hochschild--Serre, $\eta|_{(W^{[3]})_K}$ is the
pullback of some $\theta\in H^1(K,\Lambda)$. Restricting to either partial
diagonal gives zero in $H^1((W^{[2]})_K,\Lambda)$. Since $F^2$ is connected,
the map from $H^1(K,\Lambda)$ to this group is injective. Hence $\theta=0$.
The torsor representing $\eta$ is generically trivial on the normal
integral scheme $W^{[3]}$. It is therefore trivial \cite[Tag~0BQM]{Sta}.
This proves that the normalized term in degree two is zero.
\end{proof}

\subsection{The two endpoint values}
Let $f:\PP^1\times W\to X$ be a family with $f(0,-)=x$ and
$f(\infty,-)=q$. In the relative case let $C\subset X$ be a smooth
integral closed curve through $x$. Assume that the pullback of $f$ to
$\PP^1\times V$ factors through $C$ and its evaluation at $\infty$ is $q_C$.
Gluing two maps at $0$ and $\infty$ as in Section~\ref{ssec:two-gon}
gives $\Phi:D\times Q_2\to(X,C)$. Order the branches in the same
way at both nodes, with coordinates indexed by $0,\infty$. In
$H^1(D,\Lambda)=\Lambda^2/\bigl(\Lambda\cdot(1,1)\bigr)$ let $\gamma=[(0,1)]$. Define $t_j$ by
\[
 (\Phi^*c)^{1,j-1}=\gamma\boxtimes t_j(c),
 \qquad c\in H^j(X,C;\Lambda),\quad t_j(c)\in H^{j-1}(Q_2;\Lambda).
\]

\begin{prop}\label{prop:circuit-injection}
For pointed families whose endpoint maps are smooth surjections with
geometrically integral generic fibres, the circuit coefficients give
injections
\[
 \begin{aligned}
 t_2 &: H^2(X,\Lambda)\lhook\joinrel\longrightarrow H^1(W\times_X W,\Lambda),\\
 t_3 &: H^3(X,C;\Lambda)\lhook\joinrel\longrightarrow
                         H^2(W\times_X W,V\times_C V;\Lambda).
 \end{aligned}
\]
\end{prop}
\begin{proof}
Represent $c$ by a cocycle $z$ of degree $j$ in an injective
resolution on the big \'etale site of $k$, using the cone for pairs
\cite[Tag~0DDH(3)]{Sta}. The restriction of cochains to the initial
point is split by projection. Since $H^j(x,\Lambda)=H^j(x,x;\Lambda)=0$ for
$j>0$, we can choose $z$ whose restriction there is zero.
Choose $p\ne0,\infty$ and set $I=\PP^1\setminus\{p\}$. By homotopy invariance
\cite[Expos\'e~XV, Corollaire~2.2]{AGV73}, restriction at $0$ from
$I\times Q_1$ to $Q_1$ is a split quasi-isomorphism. Its kernel is
acyclic and contains $f^*z$. Take a cochain $B$ in this kernel with
$dB=f^*z$, and set $b=B|_\infty$. Then
\[
 B|_0=0,\qquad db=(f^*z)|_\infty=q^*z .
\]

Let $p_1,p_2:Q_2\to Q_1$ be the projections. Removing $p$ from both
components of $D$ gives the open two-gon $D^\circ$ with normalization
$I\amalg I$. By \eqref{eq:nodal-normalization}, the complex computing
$H^*(D^\circ\times Q_2;\Lambda)$ is the shifted cone of
\[
 R\Gamma(I\times Q_2;\Lambda)^{\oplus2}\longrightarrow R\Gamma(Q_2;\Lambda)^{\oplus2},
 \qquad (s_1,s_2)\longmapsto
 \bigl((s_1-s_2)|_0,(s_1-s_2)|_\infty\bigr).
\]
On branch $i$ the pullback of $z$ equals $d(1\times p_i)^*B$.
Subtracting the coboundary of the two primitives leaves their
differences at the nodes, namely $0$ at the origin and
$\delta b=p_1^*b-p_2^*b$ at the endpoint, up to the sign of the
cone differential. Homotopy invariance identifies the image of the
two branch restrictions with the diagonal in the two node terms.
Thus the class on $D^\circ$ is $\pm[(0,1)]\boxtimes[\delta b]$.
Normalization identifies $H^1(D,\Lambda)$ with $H^1(D^\circ,\Lambda)$, so
\[
                         t_j(c)=\pm[\delta b].
\]

Assume that $t_j(c)=0$. Take a cochain $b'$ on $Q_2$ with $db'=\delta b$.
In the total complex of \eqref{eq:two-nerves}, $db=q^*z$ removes the term
in column zero, and $db'=\delta b$ removes the resulting term in column
one, with the signs of the total differential. Hence $c\in F^2H^j(X,C;\Lambda)$.
For $j=2$ the only possible graded term is $E_\infty^{2,0}=0$.
For $j=3$ both $E_\infty^{2,1}$ and $E_\infty^{3,0}$ are zero by
Lemma~\ref{lem:nerve}. It follows that $c=0$ in each case.
\end{proof}

\begin{proof}[Proof of Theorem~\ref{thm:main}]
Take the family $W$ of Proposition~\ref{prop:onefamily} and set
$d_*=e$, the common degree of its members. Fix a prime $\ell$ invertible
in $k$ and an identification $\mu_\ell\simeq\FF_\ell$. For
$\alpha\in B_{\ell,e}(X,H)$ let $\mathcal T_\alpha$ be the locus of total
trace zero in $\mathcal P_{2e}$. By Lemma~\ref{lem:trace-locus}, $\alpha$
vanishes on each normalized component of every map in
$(\mathcal T_\alpha)_a$. Given $(w_1,w_2)\in W\times_XW$, the two
component maps of its two-gon have degree $e$, so the two-gon belongs
to $\mathcal T_\alpha$. By \eqref{eq:smooth-polygon}, these two-gons
give a morphism $W\times_XW\to M_b$ to the smooth fixed-domain locus.
Pulling back \eqref{eq:polygon-evaluation} along this morphism gives
$(\Phi^*\alpha)^{1,1}=0$, where $\Phi$ is evaluation on the two-gons.
Thus $t_2(\alpha)=0$ and Proposition~\ref{prop:circuit-injection}
gives $\alpha=0$.

By Poincar\'e duality and the projection formula \cite[VI, Theorem~11.1]{Mil80},
the pairing
\[
 H^2(X,\mu_\ell)\times H^{2n-2}(X,\FF_\ell(n-1))
       \longrightarrow\FF_\ell
\]
is perfect and satisfies
$\langle a,\cl_\ell(u_*[\PP^1])\rangle=\Tr_{\PP^1}(u^*a)$.
The annihilator of the classes with $\deg_Hu\le e$ is therefore
$B_{\ell,e}(X,H)=0$. These classes span $H^{2n-2}(X,\FF_\ell(n-1))$.
Set $L=H^{2n-2}(X,\ZZ_\ell(n-1))$ and let $L_0$ be the submodule
generated by the corresponding integral classes. Since their reductions
factor through $L/\ell L\hookrightarrow H^{2n-2}(X,\FF_\ell(n-1))$,
we have $L=L_0+\ell L$. The module $L$ is finitely generated
\cite[Expos\'e~I, (0.1.2)]{GRR72}, so Nakayama's lemma gives $L=L_0$.
The degree $e$ was fixed before $\ell$.
\end{proof}

\begin{cor}\label{cor:surface-restriction}
Let $X$ be smooth projective and separably rationally connected of dimension at least three over
an algebraically closed field $k$, and let $m$ be a prime power
invertible in $k$. For every $x\in X(k)$ and $\beta\in B_1(X)/m$
there is an embedded very free rational curve
$C\subset X$ through $x$, of class $\beta$ modulo $m$, for which
restriction induces an injection
\[
 H^3(X,C;\Lambda)\lhook\joinrel\longrightarrow
 \prod_{\substack{C\subset S\subset X,\ \dim S\le2\\S\ {\rm closed,\ reduced}}}
 H^3(S,C;\Lambda).
\]
\end{cor}
\begin{proof}
Choose $C$ and the compatible families $V\to W$ by
Proposition~\ref{prop:compatible}. If $\xi$ restricts to zero on every
$(S,C)$, Proposition~\ref{prop:relative-polygon} gives
$(\Phi^*\xi)^{1,2}=0$. Hence $t_3(\xi)=0$, and
Proposition~\ref{prop:circuit-injection} gives $\xi=0$.
\end{proof}

\section{One-cycles and surface support}\label{sec:geometric}
In this section, we use restriction to surface pairs to prove
injectivity of the finite cycle class map and generation of third
homology by surfaces. We then pass to $\ZZ_\ell$ coefficients.

\subsection{The boundary of a relative class}
For an embedded rational curve $C\simeq\PP^1$, the boundary
$H_3(X,C;\Lambda)\to H_2(C,\Lambda)$ takes values in $\Lambda[C]$.
We compare this boundary with the corresponding map for a surface
containing $C$.

\begin{prop}\label{prop:finite-outcomes}
Let $X$ be smooth projective separably rationally connected of positive
dimension. For each invertible prime power $m$, the cycle class map
$\cl_m:B_1(X)/m\to H_2(X,\Lambda)$ is injective, and
$H_3(X,\Lambda)=j_*H_3(S,\Lambda)$ for some closed reduced
$j:S\hookrightarrow X$ of dimension at most two.
\end{prop}
\begin{proof}
For $\dim X\le2$ take $S=X$ and apply Lemma~\ref{lem:surface-characters}.
Assume that $\dim X\ge3$. Take $\beta\in\ker\cl_m$. By
Corollary~\ref{cor:surface-restriction}, there is a curve $C\simeq\PP^1$
of class $\beta$ modulo $m$ for which the restrictions to the pairs
$(S,C)$ are jointly injective. The group $H^3(X,C;\Lambda)$ is finite.
For each nonzero $\xi$ in it choose $S_\xi$ with
$\xi|_{(S_\xi,C)}\ne0$, and put $S=(C\cup\bigcup_{\xi\ne0}S_\xi)_{\rm red}$.
Restriction to $(S,C)$ is injective, also with coefficients $\Lambda(1)$
since $k$ is algebraically closed. Dualizing with coefficients $\Lambda$
gives the middle surjection in the homology sequences of the two pairs.
\[
 \begin{tikzcd}[row sep=large,column sep=large]
 H_3(S) \arrow[r] \arrow[d] &
 H_3(S,C) \arrow[r,"\partial_S"] \arrow[d,two heads] &
 H_2(C) \arrow[r] \arrow[d,equal] & H_2(S) \arrow[d] \\
 H_3(X) \arrow[r] & H_3(X,C) \arrow[r,"\partial_X"] &
 H_2(C) \arrow[r] & H_2(X).
 \end{tikzcd}
\]
Since $\cl_m(\beta)=0$, exactness of the lower row gives
$u\in H_3(X,C)$ with $\partial_Xu=[C]$. Take a lift
$\widetilde u\in H_3(S,C)$. Commutativity gives
$\partial_S\widetilde u=[C]$, so $[C]$ maps to zero in $H_2(S)$.
Lemma~\ref{lem:surface-characters} gives $[C]=0$ in $B_1(S)/m$.
Its pushforward to $B_1(X)/m$ is $\beta$, which proves injectivity.

For the assertion on $H_3$ take $\beta=0$ and use the same diagram.
For $z\in H_3(X)$ take a lift $\widetilde z\in H_3(S,C)$ of its
relative image. Then $\partial_S\widetilde z=0$. By exactness take
$v\in H_3(S)$ with relative image $\widetilde z$. The classes
$j_*v$ and $z$ have the same image in $H_3(X,C)$, and
$H_3(X)\to H_3(X,C)$ is injective since $H_3(C)=0$. Thus $j_*v=z$.
\end{proof}

\subsection{Integral one-cycle classes}
Write $B=B_1(X)$. To pass from $B/\ell^v$ to $B\otimes\ZZ_\ell$ we
need $\bigcap_{v\ge1}\ell^v(B\otimes\ZZ_\ell)=0$.

\begin{lem}\label{lem:separated}
Let $X$ be smooth projective rationally chain connected over an
algebraically closed field $k$, and set $B=B_1(X)$. There is an integer $N>0$ such that
$NB$ is finitely generated. For every prime $\ell$, the
$\ZZ_\ell$-module $B\otimes\ZZ_\ell$ is $\ell$-adically separated.
\end{lem}
\begin{proof}
Fix a very ample line bundle $H$ on $X$. By \cite[Proposition~3.1]{TZ14}
there are an integer $N>0$ and a finite-type family of effective
one-cycles with rational components such that $N\CH_1(X)$ is contained
in the subgroup generated by the pushforwards of these components.
The total $H$-degree of a fibre is constant on each member of a finite
stratification of the base. Take an upper bound $d$ for these degrees.
Then each component is represented, after pushforward, by a map
$\PP^1\to X$ of degree at most $d$. The scheme
$\operatorname{Hom}_{\le d}(\PP^1,X)$ has finitely many connected
components, and the class in $B$ is constant on each. Hence $NB$ is a
subgroup of a finitely generated abelian group and is finitely generated.

Set $L=B\otimes\ZZ_\ell$ and $a=v_\ell(N)$. By flatness,
$\ell^aL=NL=(NB)\otimes\ZZ_\ell$ is a finitely generated
$\ZZ_\ell$-module. Its $\ell$-adic separatedness gives
\[
 \bigcap_{v\ge0}\ell^v L=\bigcap_{r\ge0}\ell^r(\ell^aL)=0 .
\]
\end{proof}

For smooth projective separably rationally connected $X$ of positive
dimension, we shall prove
\begin{equation}\label{eq:geometric-cycle-isomorphism}
 \cl_{\ZZ_\ell}:B_1(X)\otimes\ZZ_\ell
    \xrightarrow{\ \sim\ } H_2(X,\ZZ_\ell)
 \qquad(\ell\ne\operatorname{char}k).
\end{equation}

\begin{proof}[Proof of Theorem~\ref{thm:griff}]
Set $B=B_1(X)$ and $L=B\otimes\ZZ_\ell$. By Theorem~\ref{thm:main},
$c=\cl_{\ZZ_\ell}:L\to H_2(X,\ZZ_\ell)$ is surjective.
Take $z\in\ker c$. For every $v\ge1$ the reduction of $z$ in
$L/\ell^vL=B/\ell^vB$ has zero finite cycle class. By
Proposition~\ref{prop:finite-outcomes}, $z\in\ell^vL$. Since $X$
is rationally chain connected, Lemma~\ref{lem:separated} gives
$\bigcap_{v\ge1}\ell^vL=0$. Thus $c$ is injective. Flatness identifies
$L[\ell^v]=B[\ell^v]\otimes\ZZ_\ell=B[\ell^v]$ for each $v$.
Taking their union gives $\operatorname{Griff}_{1,\ell}(X)=0$.

For $m=\ell^v$, Proposition~\ref{prop:finite-outcomes} embeds $B/m$
in $H_2(X,\Lambda)$. As $\Lambda$ is injective over itself, every character
of $B/m$ extends to $H_2(X,\Lambda)$. Finite duality identifies the
extension with a class in $H^2(X,\mu_m)$, whose value on a curve is
\eqref{eq:cycle-functional}. This proves \eqref{eq:characters}.
\end{proof}

\begin{proof}[Proof of Corollary~\ref{cor:complex}]
We may assume that $\dim X>0$, since both groups vanish for a point.
Fix $H$, set $L=H_2(X(\CC),\ZZ)$ and let $L_0$ be the subgroup
generated by the rational curve classes of $H$-degree at most $d_*(X,H)$.
For each prime $\ell$ the comparison isomorphism with finite coefficients
\cite[Expos\'e~XVI, Th\'eor\`eme~4.1]{AGV73}, followed by inverse limit
and Poincar\'e duality, gives
\[
 L\otimes\ZZ_\ell\xrightarrow{\ \sim\ }H_2(X,\ZZ_\ell).
\]
Here $X(\CC)$ has finite CW type, and the compatible roots
$\exp(2\pi i/\ell^v)$ identify the Tate twists. The isomorphism
preserves the fundamental class of each curve by compatibility with
trace on its normalization.

It follows from Theorem~\ref{thm:main} that $(L/L_0)\otimes\ZZ_\ell=0$
for every $\ell$. By \eqref{eq:geometric-cycle-isomorphism} and flatness, the same
holds for the kernel and cokernel of $B_1(X)\to L$. If an abelian
group $A$ is nonzero, take a nonzero cyclic subgroup $A'\subset A$.
For some prime $\ell$ the group $A'\otimes\ZZ_\ell$ is nonzero and
injects into $A\otimes\ZZ_\ell$. Thus all three groups vanish.
\end{proof}

\subsection{Third homology with finite, integral and divisible coefficients}
Write $\Lambda_v=\ZZ/\ell^v$, with transition maps $\Lambda_v\to \Lambda_{v+1}$ given
by $a\mapsto\ell a$.

\begin{proof}[Proof of Theorem~\ref{thm:surface}]
In dimension at most one $H_3=0$. For finite coefficients,
Proposition~\ref{prop:finite-outcomes} gives
$N_2H_3(X,\Lambda_v)=H_3(X,\Lambda_v)$.
Proper pushforward commutes with the transition maps, so taking the
direct limit gives the equality for $\QQ_\ell/\ZZ_\ell$.

For $\dim X=2$ the identity of $X$ gives the integral assertion.
Assume that $\dim X\ge3$, and set
$L=H_3(X,\ZZ_\ell)$ and $L_v=H_3(X,\Lambda_v)$. The coefficient
sequence identifies $L/\ell^vL$ with a subgroup of $L_v$. Since $X$
admits a very free curve, it is separably rationally connected in codimension one. By
\cite[Claim~5.23]{Tia25} we have
\[
 \widetilde N_2L=N_2L
   =\varprojlim_v\bigl((L/\ell^vL)\cap N_2L_v\bigr)
   =\varprojlim_v L/\ell^vL=L .
\]
The third equality uses $N_2L_v=L_v$, and the last uses finite
generation of $L$ over $\ZZ_\ell$.
\end{proof}

\section{The cycle class map over a finite field}\label{sec:arithmetic}
In this section, we deduce the integral Tate conjecture for one-cycles
from the geometric cycle class isomorphism and surface support.
Let $Y_0$ be smooth projective and geometrically integral of dimension
$d\ge2$ over $k_0=\FF_q$. For $Y=(Y_0)_{\overline{\FF}_q}$ and a
prime $\ell\nmid q$, denote the geometric and arithmetic cycle class
maps by
\begin{equation}\label{eq:arithmetic-groups}
 \begin{aligned}
 c_Y &: B_1(Y)\otimes\ZZ_\ell
     \longrightarrow H^{2d-2}_{\et}(Y,\ZZ_\ell(d-1)),\\
 c_0 &: \CH_1(Y_0)\otimes\ZZ_\ell
     \longrightarrow H^{2d-2}_{\et}(Y_0,\ZZ_\ell(d-1)).
 \end{aligned}
\end{equation}
Set $G=\operatorname{Gal}(\overline{\FF}_q/k_0)$, let $F\in G$ be
arithmetic Frobenius, and put
\[
 M=H^{2d-2}_{\et}(Y,\ZZ_\ell(d-1)),\qquad
 H=H^{2d-3}_{\et}(Y,\ZZ_\ell(d-1)),\qquad N=N^{d-2}H .
\]
Here $N$ is the ordinary coniveau subgroup. It is $G$-stable since
conjugation preserves supports.

\begin{prop}\label{prop:finite-criterion}
Assume that $Y$ is separably rationally connected in codimension one
and that $c_Y$ is an isomorphism. For $D=H/N$ there are isomorphisms
\begin{equation}\label{eq:arithmetic-cokernel}
 \operatorname{coker}(c_0)\simeq H^1(k_0,D)\simeq D/(F-1)D .
\end{equation}
In particular, $c_0$ is surjective if $N=H$.
\end{prop}
\begin{proof}
Continuous Hochschild--Serre and purity give the exact sequence
\begin{equation}\label{eq:hs}
 0\longrightarrow H^1(k_0,H)\xrightarrow{\iota}
 H^{2d-2}_{\et}(Y_0,\ZZ_\ell(d-1))\xrightarrow{\rho}M^G
 \longrightarrow0 .
\end{equation}
Let $A_0$ be the submodule of $\CH_1(Y_0)\otimes\ZZ_\ell$ generated
by cycles algebraically equivalent to zero over $k_0$. By
\cite[Theorem~7]{KT25}, geometric restriction induces the first
isomorphism below. The second follows from $c_Y$ and flatness of
$\ZZ_\ell$ applied to $\ker(F-1)$, giving
\[
 (\CH_1(Y_0)\otimes\ZZ_\ell)/A_0
 \simeq B_1(Y)^G\otimes\ZZ_\ell \simeq M^G.
\]
Thus $\rho c_0$ is surjective with kernel $A_0$. By
\cite[Theorem~5.16]{Tia25}, $N$ equals the strong coniveau subgroup.
The description of the Abel--Jacobi image in
\cite[Proposition~5.6 and Lemma~4.4]{SS25} now gives
\[
 \iota^{-1}(c_0(A_0))
   =\operatorname{im}\!\left[H^1(k_0,N)\to H^1(k_0,H)\right].
\]
Taking the quotient in \eqref{eq:hs} gives \eqref{eq:arithmetic-cokernel},
since $H^1(k_0,-)$ on finitely generated $\ZZ_\ell$-modules is
the right exact functor of Frobenius coinvariants
\cite[proof of Lemma~5.3]{SS25}.
\end{proof}

\begin{proof}[Proof of Theorem~\ref{thm:tate}]
For $d=1$ the class of $[X_0]$ generates $H^0(X_0,\ZZ_\ell)$.
Assume that $d\ge2$ and set $k=\overline{\FF}_q$ and
$X=(X_0)_k$. By hypothesis there is a fibration $\pi:X\to C$ over
a smooth projective $k$-curve with smooth separably rationally
connected general fibre. The dominant map $\pi$ is flat, since $X$
is integral and the local rings of $C$ at closed points are discrete
valuation rings. Take a very free map $u:\PP^1\to X_c$ on a smooth
general fibre. Since $H^1(\PP^1,u^*T_{X_c})=0$, the relative Hom
scheme is smooth over $C$ at $u$ \cite[II, Theorem~1.7]{Kol96}.
Ampleness is open, so the geometric generic fibre also admits a
very free map. Apply Proposition~\ref{prop:fibration} to $\pi$.
For $Y=X$, purity and the chosen roots over $k$ identify its conclusions
on the underlying $\ZZ_\ell$-modules with
\[
 c_X:B_1(X)\otimes\ZZ_\ell\xrightarrow{\ \sim\ }M,\qquad N=H .
\]
The tangent sequence of $\pi$ along $u$ has quotient
$T_{C,c}\otimes_k\OO_{\PP^1}$ and splits since
$H^1(\PP^1,u^*T_{X_c})=0$. Thus $u^*T_X$ is the sum of an ample
bundle and $\OO_{\PP^1}$. By Definition~\ref{def:src-one}, $X$ is
separably rationally connected in codimension one.
Proposition~\ref{prop:finite-criterion} now gives the asserted
surjectivity for $X_0$.
\end{proof}

\section{A local--global principle for zero-cycles}\label{sec:local-global}
In this section, we use the Weil restriction along a pencil
$C\to\PP^1$ to compare the one-cycles and third homology of a
fibration $X\to C$ with those of a separably rationally connected variety.

\subsection{A projective model of the Weil restriction}\label{subsec:Weil}
Let $\pi:X\to C$ be flat and projective over a smooth projective
connected curve over an algebraically closed field $k$. Assume $X$ is
smooth integral and the generic fibre is smooth and geometrically integral.
Let $B\subset C$ be the finite set of nonsmooth values. The fibres of
$\pi$ are connected by Stein factorization, so its smooth fibres are
integral. Choose a line bundle $L$ of degree $n\ge2g(C)+3$. A
basepoint-free pencil in $|L|$ gives a map $g:C\to\PP^1$. Write
$Y=\operatorname{Res}_{C/\PP^1}(X)$ and $U=\PP^1\setminus\operatorname{Br}(g)$.

\begin{lem}\label{lem:weil-pencil}
A general pencil in $|L|$ defines a finite separable $g$ which is
injective on $B$ and \'etale above $g(B)$. Each nonreduced fibre has
one double point and all its other points are simple. The variety
$Y$ is smooth and integral over $k$, and $Y\to\PP^1$ is smooth
over $\PP^1\setminus g(B)$.
\end{lem}
\begin{proof}
For a zero-dimensional subscheme $Z\subset C$ of length at most four,
the bound on $\deg L$ gives $\deg(\omega_C\otimes L^{-1}(Z))<0$.
By Serre duality $H^1(C,L(-Z))=0$. Thus containment of a fixed $Z$
imposes $\operatorname{length}(Z)$ independent conditions in $|L|$.
Consider the divisors containing one of
\[
 3c,\quad 2c+2c',\quad b+2c,\quad 2b,\quad b+b',
\]
where $b,b'\in B$ and the points in each expression are distinct.
Allowing $c,c'$ to vary, each locus still has codimension at least two.
A general line in $|L|$ avoids their union. Its pencil is basepoint
free and contains a reduced divisor. Hence $g$ is finite separable,
is injective on $B$, is \'etale over $g(B)$, and has the asserted
nonreduced fibres.

Since $B\simeq g(B)$ and $g(B)\cap\operatorname{Br}(g)=\varnothing$,
$Y$ is smooth and irreducible by \cite[Proposition~4.5(i)]{Wit12}.
Over $\PP^1\setminus g(B)$, Weil restriction along $g$ preserves the
smoothness of $\pi$ \cite[\S7.6, Theorem~4 and Proposition~5(h)]{BLR90}.
\end{proof}

For $T\to\PP^1$, a $T$-point of $Y$ is a section over
$C_T=C\times_{\PP^1}T$. The graph of this section in $X\times_k T$ is finite flat
of degree $n$ over $T$, hence defines a $T$-point of $\operatorname{Hilb}^n(X)$.

\begin{lem}\label{lem:weil-hilbert-model}
For a general pencil in $|L|$, there is a smooth projective
compactification $W$ of $Y$ on which the structural and graph maps
extend to morphisms $W\to\PP^1$ and $W\to\operatorname{Hilb}^n(X)$.
Over $U$ one has $W_U=Y_U$.
\end{lem}
\begin{proof}
Set $P=\operatorname{Hilb}^n(X)\times_{\operatorname{Sym}^n C}\PP^1$.
The first map to $\operatorname{Sym}^n C$ is the norm followed by
pushforward to $C$ \cite[\S4]{ES14}. The second sends $t\in\PP^1$
to the divisor $g^{-1}(t)$. Here divided powers over $k$ agree with
symmetric powers. A $T$-point of $P$ is
a graph if projection to $C$ is a closed immersion on every fibre.
Indeed the image divisor must then be $C_T$, since
$\operatorname{Hilb}^n(C)=\operatorname{Sym}^n C$. This identifies
$Y$ with an open of $P$. Let $P'$ be its reduced closure. Over $U$
every subscheme is a graph, so $P'_U=Y_U$. By Lemma~\ref{lem:weil-pencil}
each remaining fibre of $g$ has just one double point $c$. The simple
points give smooth factors and $\pi$ is smooth above $c$.

Take local parameters $u$ at $c$ and $t$ at $g(c)$. In the completed
local ring the double divisor is given by
$u^2-\alpha(t)u+\beta(t)=0$, where $\alpha(0)=\beta(0)=0$. Smoothness
of $C$ gives $\beta'(0)\ne0$. At two distinct points above $c$ the
equations $u_1+u_2=\alpha(t)$ and $u_1u_2=\beta(t)$ have independent
linear parts. At a punctual boundary point $u$ does not generate the
length-two algebra. Take a fibre coordinate $w$ which generates it.
In the basis $1,w$ write $w^2-\sigma w+\rho=0$ and $u=b+aw$.
At the point $a=b=\sigma=\rho=0$, and the coefficients of the remaining
fibre coordinates are free. The trace and norm of $u$ give
\[
 2b+a\sigma=\alpha(t),\qquad b^2+ab\sigma+a^2\rho=\beta(t).
\]
For $\operatorname{char}k\ne2$ the two linear parts are independent,
so the local ring is regular.

Assume that $\operatorname{char}k=2$. In $|L|$ the local coefficients
$\alpha,\beta$ are independent parameters transverse to the locus
of divisors containing $2c$, by surjectivity of restriction to $2c$.
The reduced discriminant has equation $\alpha=0$. A general pencil
meets this smooth divisor transversely. Take $t=\alpha$ and write
$\beta(t)=t\,v(t)$ with $v(0)\ne0$. The first equation gives
$t=a\sigma$. Substitution in the second gives
\[
 b^2=a\sigma',\qquad
 \sigma'=\sigma\bigl(v(a\sigma)-b\bigr)-a\rho .
\]
Since $\partial\sigma'/\partial\sigma$ is a unit, the completed local
ring is a power series ring over $k[[a,b,\sigma']]/(b^2-a\sigma')$.
This is a domain, and $a\ne0$ is the graph locus in this chart. Thus
the same equation gives the completed local ring of $P'$ at the point.
Blowing up the vertex of this cone gives the total space of $\OO_Q(-1)$
over the smooth conic $Q=\{b^2=a\sigma'\}\subset\PP^2$. Excellence identifies the completed ideal of the reduced
singular locus with $(a,b,\sigma')$. Blowup along this ideal is the pullback
of the blowup on $P'$ by flat base change \cite[Tag~0805]{Sta}, so blowing up the reduced
singular locus of $P'$ gives a smooth projective $W$. Both maps extend
by composition with $W\to P'$, and $W$ agrees with $Y$ over $U$.
\end{proof}

\subsection{The correspondence with the total space}
Let $\bar\eta_C$ be a geometric generic point of $C$. Over a reduced
fibre $g^{-1}(t)=\{c_1,\ldots,c_n\}$, we have $Y_t=\prod_j X_{c_j}$.
A section of $\pi$ lets us vary a point in one factor while fixing the
points in the others.

\begin{prop}\label{prop:fibration}
Let $\pi:X\to C$ be a flat projective morphism from a smooth integral
variety to a smooth projective connected curve over an algebraically
closed field $k$. If $X_{\bar\eta_C}$ is smooth and separably rationally connected of positive
dimension, then for each prime $\ell$ invertible in $k$ one has
\begin{equation}\label{eq:local-global-geometric}
 B_1(X)\otimes\ZZ_\ell\xrightarrow{\ \sim\ } H_2(X,\ZZ_\ell),
 \qquad N_2H_3(X,\ZZ_\ell)=H_3(X,\ZZ_\ell).
\end{equation}
\end{prop}
\begin{proof}
Take a general pencil $g:C\to\PP^1$ and the compactification
$q:W\to\PP^1$ of Lemma~\ref{lem:weil-hilbert-model}.
By the section theorem of de Jong and Starr \cite{dJS03}, take a
section $s_0$ of $\pi$. Since $d\pi\circ ds_0=1$, $\pi$ is smooth
along $s_0(C)$. In the smooth locus remove, for each $c\in B$, the
components of the fibre not containing $s_0(c)$. This gives an open
$X^\circ$ containing $s_0(C)$, smooth over $C$ with geometrically
irreducible fibres. The very free locus of the smooth projective separably rationally connected
geometric generic fibre is the whole fibre \cite[Definition--Theorem~1.1
and (1.2)]{Kol99}. Set $M=g^*\OO_{\PP^1}(2)$. The deformation of
sections by very free curves \cite[Lemma~25]{HT06}, in the form of
\cite[Proposition~3.19(iii)]{Sta09} with $a=\deg M$ and no prescribed
points, gives a section $s$ with $H^1(C,s^*T_{X/C}\otimes M^{-1})=0$.
Here $s^*T_{X/C}$ is the normal bundle of $s(C)$ in $X^\circ$.

Let $\tau:\PP^1\to Y$ be the section corresponding to $s$. The Weil
restriction of $X^\circ\to C$ is smooth over $\PP^1$ along $\tau$.
By adjunction, a first-order deformation of $\tau$ over an open
$V\subset\PP^1$ is a deformation of $s$ over $g^{-1}V$. Hence
$\tau^*T_{W/\PP^1}=g_*s^*T_{X/C}$ and, by the projection formula,
\[
 H^1(\PP^1,\tau^*T_{W/\PP^1}(-2))
    = H^1(C,s^*T_{X/C}\otimes M^{-1})=0 .
\]
Thus $\tau^*T_{W/\PP^1}$ is ample. Since $d\tau$ splits the tangent
sequence, $\tau^*T_W=\tau^*T_{W/\PP^1}\oplus\OO(2)$ is ample as well.

Set $U_0=\PP^1\setminus(\operatorname{Br}(g)\cup g(B))$ and
$C^\circ=g^{-1}(U_0)$. For $c\in C^\circ$ and $x\in X_c$, take the
point of $Y_{g(c)}$ with value $x$ at $c$ and $s(c')$ at every other
$c'\in g^{-1}(g(c))$. Since the diagonal in $C^\circ\times_{U_0}C^\circ$
is open and closed, this defines a morphism on $\pi^{-1}(C^\circ)$.
Let $\Gamma_i$ be the graph closure of the resulting map
$i:X\dashrightarrow W$. Let $\mathcal Z\subset W\times X$ be the
pullback of the universal subscheme along $W\to\operatorname{Hilb}^{\deg g}(X)$.
Writing $\Gamma_f$ for the graph of a morphism $f$, set
$E=[\mathcal Z]$ and $J={}^t\Gamma_g\circ\Gamma_g-\Delta_C$. We claim
\begin{equation}\label{eq:sheet-identity}
 E\circ[\Gamma_i]=\Delta_X+\Gamma_s\circ J\circ\Gamma_\pi
                 \quad\text{in }\CH_{\dim X}(X\times X).
\end{equation}
The left-hand side is represented by the pushforward of
$[\Gamma_i\times_W\mathcal Z]$, since $\mathcal Z\to W$ is finite
flat \cite[\S16.1]{Ful98}. All its components dominate $X$. Likewise
$C\times_{\PP^1}C\to C$ is finite flat and generically \'etale.
Its diagonal has multiplicity one. The remaining generic sheets
represent $J$ after taking their closures. Pullback by the flat map
$\pi$ and pushforward by $s$ also give cycles dominating $X$. We may
therefore compare the two sides at the geometric generic point $x$ of
$X$. The zero-cycle defined by $i(x)$ is $x$ together with $s(c')$
on each remaining sheet, each with multiplicity one. This proves
\eqref{eq:sheet-identity}.

For a smooth projective variety $Y$ write $c_Y:B_1(Y)\otimes\ZZ_\ell\to
H_2(Y,\ZZ_\ell)$. A correspondence in $\CH_{\dim Y}(Y\times Y')$
commutes with cycle classes \cite[Proposition~2.19]{Tia25} and preserves
$N_2H_3$ \cite[Lemma~2.3]{SS25}. It acts on $\ker c_Y$,
$\operatorname{coker}c_Y$ and $H_3(Y,\ZZ_\ell)/N_2H_3(Y,\ZZ_\ell)$.
For $Y=W$ these three groups vanish by
\eqref{eq:geometric-cycle-isomorphism} and Theorem~\ref{thm:surface},
since $\tau$ is very free. For $Y=C$ they vanish because $c_C$ is an
isomorphism and $H_3(C,\ZZ_\ell)=0$. In \eqref{eq:sheet-identity}
the correspondences through $W$ and $C$ therefore act by zero on all
three groups for $X$. Their difference is the identity.
\end{proof}

\begin{proof}[Proof of Theorem~\ref{thm:local-global}]
Let $\pi:X\to C$ be the base change of $\pi_0:X_0\to C_0$ to
$k=\overline{\FF}_q$. By flatness every component of $X$ dominates
$C$. Since $X$ is smooth and its generic fibre is geometrically
integral, $X$ is integral. A very free map on the smooth geometric
generic fibre spreads out after a finite extension of $k(C)$, and
its tangent pullback remains ample over an open set. Thus $\pi$ has
separably rationally connected general fibre. Applying
Theorem~\ref{thm:tate} to the $(r+1)$-fold $X_0$ gives
\[
 \CH_1(X_0)\otimes\ZZ_\ell\twoheadrightarrow H^{2r}(X_0,\ZZ_\ell(r)).
\]
Apply the criterion of Saito \cite[Corollary~(8-6)]{Sai89} and
Colliot-Th\'el\`ene \cite[Proposition~3.2]{CT99} in the form of
\cite[Theorem~6.2(1)]{Tia25}. For each $m=\ell^v$ it gives a single
$z_m\in\CH_0(V)$ with $\cl_{w,m}((z_m)_{K_w})=\cl_{w,m}(z_w)$ for
all $w$. Taking the proper trace for $m=\ell$ gives
$\deg z_\ell\equiv\deg z_w\bmod\ell$, as required.
\end{proof}

\bibliographystyle{amsalpha}
\bibliography{references}
\end{document}